\documentclass[preprint,11pt]{elsarticle}
\usepackage[a4paper,margin=1in]{geometry}
\usepackage[x11names]{xcolor}
\usepackage[T1]{fontenc}
\usepackage{lmodern,microtype}
\usepackage{amsmath,amssymb,amsthm,mathtools}
\usepackage{booktabs}
\usepackage[hidelinks]{hyperref}
\usepackage{longtable}
\usepackage{tikz}
\usepackage{enumitem}
\usetikzlibrary{positioning}
\usepackage{comment}
\usepackage{float}
\usetikzlibrary{arrows.meta, shapes.arrows, decorations.pathreplacing, calc}
\newtheorem{theorem}{Theorem}[section]
\newtheorem{proposition}[theorem]{Proposition}
\newtheorem{lemma}[theorem]{Lemma}
\newtheorem{problem}[theorem]{Problem}
\newtheorem{corollary}[theorem]{Corollary}
\theoremstyle{remark}

\numberwithin{equation}{section}
\newcommand{\E}{\mathbb E}
\newcommand{\Prob}{\mathbb P}
\newcommand{\Var}{\operatorname{Var}}

\newcommand{\calP}{\mathcal P}

\newcommand{\f}[2]{\frac{#1}{#2}}
\journal{Journal of Combinatorial Theory, Series B}
\hypersetup{pdftitle={Counting subcube partitions of the hypercube},pdfsubject={Asymptotic enumeration, hypergraph matchings, and square packings}}
\makeatletter
\def\ps@pprintTitle{\let\@oddhead\@empty\let\@evenhead\@empty\def\@oddfoot{\hfil\thepage\hfil}\let\@evenfoot\@oddfoot}
\makeatother
\begin{document}
\begin{frontmatter}
\title{On some problems of subcube partitions}
\author[aff1,aff2]{Manting Guo\fnref{fund}}
\ead{kingsleyrex@sjtu.edu.cn}
\author[aff1]{Peiru Kuang\fnref{fund}}
\ead{peiru_k@sjtu.edu.cn}
\author[aff1]{Yan Wang\fnref{fund1}}
\ead{yan.w@sjtu.edu.cn}

\address[aff1]{School of Mathematical Sciences,
Shanghai Jiao Tong University, Shanghai 200240, China}
\address[aff2]{Shenzhen Loop Area Institute, Shenzhen}

\fntext[fund]{Supported by Shanghai Institute for Mathematics and Interdisciplinary Sciences (SIMIS-ID-26-AMS-003).}
\fntext[fund1]{Supported by National Key R\&D Program of China under Grant No. 2022YFA1006400 and National Natural Science Foundation of China under Grant No. 12571376.}
\begin{abstract}


Let $f(d)$ denote the number of partitions of the $d$-dimensional hypercube into subcubes, and let $f_S(d)$ count those whose part dimensions belong to $S$. In this paper, we resolve several counting problems posed by Alon, Balogh, and Potapov concerning the subcube partitions. First, we determine the second-order asymptotics of $\log f(d)$, proving that $\log f(d)=2^{d-1}(\log d-1+\gamma)+O(2^d d^{-1/4})$, where $\gamma=-\log(\sqrt{3}-1)-1+\sqrt{3}/2$. The same asymptotic estimate holds for $f_{\le 2}(d)$ and $f_{\{1,2\}}(d)$. Thus, allowing subcubes of dimension at least three increases the number of partitions by only a factor of $\exp(o(2^d))$, thereby answering Problem 1.10 of Alon, Balogh, and Potapov in the affirmative.

We further determine the typical structure of a uniformly random subcube partition, showing that the proportions of vertices covered by edges and squares (two-dimensional subcubes) converge in probability to $\sqrt3-1$ and $2-\sqrt3$, respectively. For every fixed $r\ge2$, we also prove that $\log f_r(d)=(r/2^r+o(1))2^d\log d$, where $f_r(d)$ counts partitions into $r$-dimensional subcubes. This settles Problem 1.9 of Alon, Balogh, and Potapov. In the end, we also obtain asymptotic estimates for subcube partitions of $q$-ary hypercubes.
\end{abstract}

\end{frontmatter}

\section{Introduction}
\label{sec:intro}
Let $Q_d$ be the \emph{$d$-dimensional hypercube}, with vertex set $\{0,1\}^d$, in which two vertices are adjacent if and only if they differ in exactly one coordinate. A \emph{subhypercube} (or \emph{subcube} for short) is obtained by fixing some coordinates and leaving the others free. Its \emph{dimension} is the number of free coordinates. Subcubes of dimensions zero, one, and two are called \emph{singletons}, \emph{edges}, and \emph{squares}, respectively. A \emph{subcube partition} (or \emph{tiling}) is a partition of $V(Q_d)$ into the vertex sets of subcubes.

Following Alon, Balogh, and Potapov~\cite{ABP}, for $S\subseteq\{0,1,\ldots,d\}$, let $\calP_S(d)$ be the family of subcube partitions of $Q_d$ in which every part has dimension in $S$, and let $f_S(d)=|\calP_S(d)|$. We write $\calP(d)=\calP_{\{0,1,\ldots,d\}}(d)$ and $f(d)=|\calP(d)|$. For convenience, we write $f_{s_1,\ldots,s_k}(d)$ for $f_{\{s_1,\ldots,s_k\}}(d)$ and $f_{\le r}(d)$ for $f_{\{0,1,\ldots,r\}}(d)$. In particular, $m(d):=f_1(d)$ and $m'(d):=f_{\le1}(d)$ denote the numbers of perfect matchings and matchings of $Q_d$, respectively. We set $n=2^{d-1}$, the size of each bipartition class of $Q_d$, and write $Z_d=f_{\le2}(d)$ and $R_d=f_{1,2}(d)$. Clearly, $m(d)\le m'(d)\le Z_d\le f(d)$ and $m(d)\le R_d\le Z_d$. 

The problem of counting subcube partitions arises naturally in the study of Boolean networks. Bridoux, Gadouleau, and Theyssier~\cite{BGT} established a bijection between subcube partitions and bijective globally commutative Boolean networks, which motivated the enumeration problem studied by Alon, Balogh, and Potapov~\cite{ABP}. Subcube partitions also correspond to unsatisfiable hitting CNF formulas, which have been studied in connection with satisfiability and proof complexity~\cite{FilmusProof,Iwama,KullmannZhao,PeitlSzeider}.

Another connection arises in the study of Boolean functions through decision trees. Every decision tree induces a subcube partition, since the inputs reaching each leaf form a subcube. However, not every subcube partition arises in this way. Friedgut, Kahn, and Wigderson~\cite{FriedgutKahnWigderson} studied randomized subcube partitions in connection with graph properties. Kothari, Racicot-Desloges, and Santha~\cite{KothariRacicotSantha} established a separation between subcube partition complexity and decision tree complexity, and Ambainis, Kokainis, and Kothari~\cite{AmbainisKokainisKothari} subsequently obtained nearly quadratic separations between these complexity measures. Hegyv\'{a}ri~\cite{Hegyvari} related subcube partition complexity to the additive structure of the support of Boolean functions.

Subcube partitions with additional structural constraints have also been studied. Filmus, Hirsch, Kurz, Ihringer, Riazanov, Smal, and Vinyals~\cite{FilmusEtAl} investigated extremal properties of tight irreducible subcube partitions. A \emph{clique matching} in the $q$-ary cube $[q]^d$ is a collection of pairwise disjoint one-dimensional subcubes, and is \emph{perfect} if these subcubes partition $[q]^d$. Potapov~\cite{PotapovClique} showed that, for fixed $q\geq 2$, the number of perfect clique matchings in $[q]^d$ is $\exp(\Theta(q^d\log d))$ as $d\to\infty$. Tarannikov~\cite{Tarannikov} considered subcube partitions of fixed codimension and proved that, for fixed $q$ and $m$, the number of partitions of $[q]^d$ into $(d-m)$-dimensional subcubes is asymptotic to $d^{(q^m-1)/(q-1)}$ as $d\to\infty$. Note that partitions into subcubes of fixed codimension $m$ have exactly $q^m$ parts, whereas partitions into subcubes of fixed dimension $r$ have $q^{d-r}$ parts.

Related extremal problems concern partitions and coverings of discrete boxes. Alon, Bohman, Holzman, and Kleitman~\cite{AlonBohmanHolzmanKleitman} proved that every partition of a $d$-dimensional discrete box into nontrivial sub-boxes has at least $2^d$ parts. Buci\'{c}, Lidick\'{y}, Long, and Wagner~\cite{BucicEtAl} studied partitions of odd-sized discrete boxes into odd-sized proper sub-boxes. In a related covering problem, the second author and the third author~\cite{KuangWangTernary} proved that $\{0,1,2\}^d$ can be covered by at most $2(3/2)^d-1$ binary subcubes.

Subcube partitions are also related to several problems in finite geometry. Under the natural identification of $\{0,1\}^d$ with $\mathbb F_2^d$, every subcube is an affine subspace. Bamberg, Filmus, Ihringer, and Kurz~\cite{BambergEtAl} studied the more general problem of partitioning finite affine spaces into affine subspaces. In their study of bent functions, Potapov, Taranenko, and Tarannikov~\cite{PotapovBent} showed that the number of partitions of $\mathbb F_2^d$ into two-dimensional affine subspaces is $2^{d2^{d-1}+O(2^d)}$ as $d\to\infty$. D'haeseleer, Ihringer, and Schmidt~\cite{Dhaeseleer} introduced generalized ovoids in finite classical polar spaces, which provide a natural $q$-analogue of subcube partitions.

Since every perfect matching of $Q_d$ is a subcube partition, we have $m(d)\le f(d)$. The problem of determining the number of perfect matchings of the hypercube has a long history. Graham and Harary~\cite{GrahamHarary} calculated $m(d)$ for small dimensions, and \"{O}sterg\r{a}rd and Pettersson~\cite{OstergardPettersson} subsequently determined $m(7)$. Since $Q_d$ is a $d$-regular bipartite graph, bounds on permanents yield upper and lower bounds on $m(d)$. The Bregman--Minc inequality~\cite{Bregman,Radhakrishnan} gives an upper bound, while the van der Waerden permanent theorem~\cite{Egorychev,Falikman} and Schrijver's theorem~\cite{Schrijver} give lower bounds. In particular, as $d\to\infty$,
\begin{equation}\label{eq:matchingbaseline}
\log m(d)=n(\log d-1)+O\left(\frac{n\log d}{d}\right).
\end{equation}

More generally, the number of matchings in regular graphs has been studied extensively; see, for example, Alon and Friedland~\cite{AlonFriedland}, Friedland and Gurvits~\cite{FriedlandGurvits}, Csikv\'{a}ri~\cite{Csikvari}, and Davies, Jenssen, and Perkins~\cite{DJP}. In particular, Alon, Balogh, and Potapov~\cite[Proposition~1.4]{ABP} proved that $m'(d)/m(d)=\exp(\Theta(n/\sqrt d))$. It follows from~\eqref{eq:matchingbaseline} that $\log m'(d)=n(\log d-1)+O(n/\sqrt d)$.

Alon, Balogh, and Potapov~\cite{ABP} proved that $m'(d)/m(d)=\exp(\Theta(n/\sqrt d))$. Thus, allowing singleton parts increases the logarithmic count by only $o(n)$, and consequently $\log m'(d)=n(\log d-1)+o(n)$.
The situation changes when squares are allowed. Alon, Balogh, and Potapov~\cite{ABP} proved that, with $N=(d/e)^n$, one has
\begin{equation}\label{eq:ABPbaseline}
N\exp(\Omega(n))\le Z_d\le f(d)\le(d+1)^n=N\exp((1+o(1))n).
\end{equation}
They also showed that partitions without squares satisfy $f_{0,1,3,4,\ldots,d}(d)\le N\exp(O(nd^{-1/4}))$. Thus, $Z_d/m(d)=\exp(\Theta(n))$, whereas $f_{0,1,3,\ldots,d}(d)/m(d)=\exp(o(n))$. However, these estimates do not determine $\log f(d)$ up to an additive $o(n)$ term.

For every fixed positive integer $r$, there are $2^{d-r}\binom{d}{r}$ subcubes of dimension $r$ in $Q_d$, and every partition counted by $f_r(d)$ consists of exactly $2^{d-r}$ parts. Thus $f_r(d)\le\binom{2^{d-r}\binom{d}{r}}{2^{d-r}}$, and consequently $\log f_r(d)\le (r/2^r)2^d\log d+O(2^d)$. Since $r/2^r$ attains its maximum precisely at $r=1$ and $r=2$, it is natural to consider partitions into edges and squares separately.

\subsection{Main results}
In this paper, we address the following problems arising from~\cite{ABP}.

\begin{problem}[Alon, Balogh, and Potapov~\cite{ABP}]\label{p1}
\leavevmode\par
\begin{enumerate}[
    label=\textup{(\roman*)},
    leftmargin=*,
    topsep=0.4em,
    itemsep=0.6em
]
    \item Determine $f(d)$ and $f_{\le2}(d)$ up to factors of $\exp(o(n))$
    \textup{\cite[Problem~1.1(iii)--(iv)]{ABP}}.

\item Determine the limits $\lim_{d\to\infty} n^{-1} \log\bigl(f_{\le2}(d)/m'(d)\bigr)$ \\
\hphantom{Determine the limits}\llap{and\hspace{0.6em}}$\lim_{d\to\infty} n^{-1} \log\bigl(f(d)/m(d)\bigr)$
\textup{\cite[Problem~1.2(ii), (iv)]{ABP}}.

    \item Determine whether
    $f(d)/f_{\le2}(d)=\exp(o(n))$
    \textup{\cite[Problems~1.2(iii) and~1.10]{ABP}}.

    \item Determine the first-order asymptotics of
    $\log f_2(d)$
    \textup{\cite[Problem~1.9]{ABP}}.
\end{enumerate}
\end{problem}
We first recall the known results on Problem~\ref{p1}. The bounds in~\eqref{eq:ABPbaseline} imply that $\log f(d)=n\log d+O(n)$ and $\log Z_d=n\log d+O(n)$. Together with~\eqref{eq:matchingbaseline} and Proposition~1.4 in~\cite{ABP}, they also imply that both ratios in~(ii) are $\exp(\Theta(n))$. However, neither the existence nor the values of the two limits in~(ii) were established in~\cite{ABP}. Moreover, the bounds in~\eqref{eq:ABPbaseline} give only $1\le f(d)/Z_d\le\exp(O(n))$, leaving~(iii) open. For~(iv), Alon, Balogh, and Potapov~\cite[Proposition~1.7]{ABP} proved that $f_{0,2}(d)=N^{1+o(1)}$ and conjectured that $f_2(d)=N^{1+o(1)}$. More generally, for every fixed integer $r\ge2$, they proved that $N^{r/2^{r-1}-o(1)}\le f_{0,r}(d)\le f_{0,r,r+1,\ldots,d}(d)\le N^{r/2^{r-1}+o(1)}$. Their proof of the lower bound uses a result of Asratian and Kuzjurin~\cite{AsratianKuzjurin} on the number of nearly perfect matchings in uniform hypergraphs. Since $f_2(d)\le f_{0,2}(d)$, it remains to prove that $f_2(d)\ge N^{1-o(1)}$.

\medskip

Our first result determines the second-order asymptotics of both $\log f(d)$ and $\log Z_d$. For its statement, define
\begin{equation}\label{eq:constants}
p=\sqrt3-1,\qquad
\alpha=\frac{1-p}{2}=1-\frac{\sqrt3}{2},\qquad
\gamma=-\log p-\alpha.
\end{equation}
Note that $p^2=2(1-p)$ and $\gamma\approx0.17793$.

\begin{theorem}\label{thm:main}
There exists an absolute constant $C>0$ such that, for all sufficiently large $d$,
\begin{equation}\label{eq:mainchain}
\begin{split}
n(\log d-1+\gamma)-C\,n\,d^{-1/3}(\log d)^{4/3}
&\le\log R_d\le\log Z_d\le\log f(d)\\
&\le n(\log d-1+\gamma)+C\,n\,d^{-1/4}.
\end{split}
\end{equation}
Moreover, $\log Z_d\le n(\log d-1+\gamma)+C\,n\,d^{-1/3}$.
\end{theorem}

Theorem~\ref{thm:main} determines both $\log f(d)$ and $\log Z_d$ up to an additive $o(n)$ term, answering Problem~\ref{p1}(i). Together with~\eqref{eq:matchingbaseline} and $m'(d)/m(d)=\exp(o(n))$, it also shows that both limits in Problem~\ref{p1}(ii) exist and are equal to $\gamma$.
The following is an immediate consequence of Theorem~\ref{thm:main}.
\begin{corollary}\label{cor:ratios}
As $d\to\infty$, $\log(f(d)/Z_d)=O(nd^{-1/4})$ and $\log(Z_d/R_d)=O(nd^{-1/3}(\log d)^{4/3})$. Thus, $f(d)/Z_d=\exp(o(n))$.
\end{corollary}

The first estimate answers Problem~\ref{p1} (iii) affirmatively. Allowing subcubes of dimension at least three increases the number of partitions by a factor of $\exp(o(n))$. The second estimate shows that allowing singletons in addition to edges and squares also increases the count by a factor of $\exp(o(n))$.
We next describe how the vertices are distributed among parts of different dimensions in a uniformly random partition.

\begin{theorem}\label{thm:typical}
Let $P_d$ be chosen uniformly at random from any one of $\calP_{\{1,2\}}(d)$, $\calP_{\{0,1,2\}}(d)$, and $\calP(d)$. Let $S_d$, $E_d$, $U_d$, and $W_d$ denote the number of square parts, the number of edge parts, the number of singleton vertices, and the number of vertices in parts of dimension at least three in $P_d$, respectively. Then $S_d/n\to\alpha$, $E_d/n\to p$, $U_d/n\to0$, and $W_d/n\to0$ in probability as $d\to\infty$.
\end{theorem}
In particular, in a uniformly random subcube partition of $Q_d$, the proportions of vertices covered by edges and squares converge in probability to $\sqrt3-1$ and $2-\sqrt3$, respectively. Thus, with probability tending to one, all but $o(2^d)$ vertices are covered by edges and squares.
We now turn to partitions into subcubes of a fixed dimension $r\ge2$. As noted above, Alon, Balogh, and Potapov~\cite{ABP} determined the first-order asymptotics of $\log f_{0,r}(d)$. We show that the same asymptotics hold for $\log f_r(d)$.
\begin{theorem}\label{thm:fixedr}
For every fixed integer $r\ge2$, as $d\to\infty$,
\begin{equation}\label{eq:fixedr}
\log f_r(d)=\left(\frac{r}{2^{r-1}}+o(1)\right)n\log d.
\end{equation}
\end{theorem}
Taking $r=2$ in Theorem~\ref{thm:fixedr}, we obtain $\log f_2(d)=(1+o(1))n\log d$, answering Problem~\ref{p1}(iv). More generally, Theorem~\ref{thm:fixedr} implies that $\log f_r(d)=(1+o(1))\log f_{0,r}(d)$ for every fixed $r\ge2$. It would be interesting to determine $\log f_r(d)$ up to an additive $o(n)$ term.


\subsection{Applications}
Our results also give asymptotic estimates and describe the typical structure of bijective globally commutative Boolean networks and unsatisfiable hitting CNF formulas. We further determine the leading asymptotics and typical part dimensions for partitions of $q$-ary hypercubes.
\paragraph{Boolean networks}
Let $A(d)$ count bijective globally commutative Boolean networks on $d$ labeled coordinates. The correspondence of Bridoux, Gadouleau, and Theyssier~\cite{BGT} identifies each network with a subcube partition. On each part, the network flips precisely the free coordinates. This yields $A(d)=f(d)$. Theorem~\ref{thm:main} then determines $\log A(d)=n(\log d-1+\gamma)+O(nd^{-1/4})$. 
Theorem~\ref{thm:typical} also describes a uniformly random network $F_d$. The proportions of configurations $x$ with Hamming distance one or two to $F_d(x)$ converge in probability to $p$ and $(1-p)$, respectively. The proportion of fixed configurations tends to zero.

\paragraph{Hitting formulas}
Let $H(d)$ count unsatisfiable hitting CNFs on a fixed labeled set of $d$ variables, allowing unused variables and regarding clauses as unordered and non-tautological. The subcube correspondence gives $H(d)=f(d)$, so the same logarithmic estimate holds for $H(d)$. In a uniformly random such formula, the number $M_d$ of clauses satisfies $M_d/n\to\sqrt3/2$ in probability. The fractions of clauses of widths $(d-1)$ and $(d-2)$ converge to $(2-2/\sqrt3)$ and $(2/\sqrt3-1)$, respectively. Indeed these clauses correspond to edge and square parts, so their limiting fractions are $p/(p+\alpha)$ and $\alpha/(p+\alpha)$; Theorem~\ref{thm:typical} implies that all other parts together contribute $o(n)$ clauses. The fixed-dimension theorem similarly counts unsatisfiable hitting formulas in which every clause has width $(d-r)$. These are enumerative consequences of the correspondence studied in~\cite{FilmusProof,Iwama,PeitlSzeider}.

\paragraph{$q$-ary hypercubes}
The layer construction also applies to coordinate subcubes of $[q]^d$. Let $f^{(q)}_{\mathcal D}(d)$ count partitions with dimensions in a fixed set $\mathcal D\subseteq\mathbb Z_{\ge0}$. Potapov~\cite{PotapovClique} showed that the number of perfect clique matchings has logarithmic order $q^d\log d$. For even $q$, he also obtained an upper bound with leading coefficient $1/q$. Combining our layer construction with the matching count of Asratian and Kuzjurin~\cite{AsratianKuzjurin} determines the leading coefficient for arbitrary dimension restrictions.

\begin{corollary}\label{cor:alphabet}
Fix $q\ge2$ and a set $\mathcal D\subseteq\mathbb Z_{\ge0}$ containing a positive integer. Write $\beta=\max_{r\in\mathcal D}r/q^r$ and $I=\{r\in\mathcal D:r/q^r=\beta\}$. Then $\log f^{(q)}_{\mathcal D}(d)=(\beta+o(1))q^d\log d$. In a uniformly random partition, parts with dimensions in $I$ cover all but $o(q^d)$ vertices with probability tending to one.
\end{corollary}

For parts of dimension one, this yields $\log f^{(q)}_{\{1\}}(d)=(1/q+o(1))q^d\log d$, refining the order estimate in~\cite{PotapovClique}. For every $q\ge3$, parts of dimension one cover almost all vertices when all dimensions are allowed. For $q=2$, the maximum of $r/2^r$ is attained at both $r=1$ and $r=2$. In this case, Theorem~\ref{thm:typical} determines the limiting proportions of vertices covered by edges and squares.

A related consequence concerns partitions with fixed coverage. Let $0<\theta<1$ be fixed. The number $K_{q,\theta}(d)$ of matchings formed by $\lfloor\theta q^{d-1}\rfloor$ coordinate lines satisfies $\log K_{q,\theta}(d)=(\theta/q+o(1))q^d\log d$. The proofs of these estimates for $[q]^d$ appear in \ref{app:consequences}.

\subsection{Proof overview}
We outline the main ideas in the proof of Theorem~\ref{thm:main}. Since edges and squares have different sizes, existing bounds on the number of perfect matchings in uniform hypergraphs cannot be applied directly to $R_d$. We overcome this difficulty by representing pairs of disjoint edges as labeled hyperedges and assigning suitable multiplicities to squares in a $4$-uniform multihypergraph. A quantitative extension of Luria's entropy bound~\cite{LinialLuria,Luria,Radhakrishnan} (see Lemma~\ref{lem:entropy}) yields an upper bound for partitions with a prescribed number of squares, uniformly over sufficiently large balanced vertex subsets (Proposition~\ref{prop:weighted}). Since deleting all singleton parts leaves a balanced vertex subset, summing over all possible singleton sets extends the upper bound to partitions into singletons, edges, and squares on arbitrary vertex subsets (Proposition~\ref{prop:subsets}). Combining this uniform bound with the coordinate encoding of Alon, Balogh, and Potapov~\cite{ABP} to count parts of dimension at least three yields the upper bound for $f(d)$ via Lemma~\ref{lem:highdimcount}. Related applications of entropy methods and partition functions include the enumeration of independent sets in regular bipartite graphs~\cite{Kahn} and in the hypercube~\cite{Galvin,JenssenPerkins}.

For the lower bound, we study a weighted square packing model and estimate its partition function via a deletion recursion (Lemmas~\ref{lem:recursion}--\ref{lem:freeenergy}). With probability bounded away from zero, a random packing contains close to $\alpha n$ squares and leaves a residual graph in which almost all vertices have degree close to $pd$ (Lemma~\ref{lem:goodpackings}). Combining the count of such packings with the van der Waerden permanent theorem after suitable regularization yields many partitions with few singletons (Proposition~\ref{prop:almostcomplete}). Finally, we combine partitions of two parallel copies of $Q_{d-1}$ with identical singleton sets, joining corresponding singletons to form edges (Lemma~\ref{lem:layers}), thereby obtaining the lower bound for $R_d$.

The proof of Theorem~\ref{thm:typical} relies on the upper bound in Proposition~\ref{prop:weighted} for partitions with a prescribed number of squares. Combined with the lower bound in Theorem~\ref{thm:main}, it yields exponential concentration of the number of squares around $\alpha n$ for partitions into edges and squares. For partitions allowing singletons, Lemma~\ref{lem:direction} shows that partitions with many singletons are exponentially rare, and Proposition~\ref{prop:weighted} applies to the remaining vertices. For unrestricted partitions, Lemma~\ref{lem:highdimtail} shows that with high probability only $O(nd^{-1/4})$ vertices belong to parts of dimension at least three. Replacing these parts by singletons gives a map to $\calP_{\{0,1,2\}}(d)$ that preserves the number of squares and does not decrease the number of singletons. The encoding in the proof of Lemma~\ref{lem:highdimcount} bounds the number of preimages by $\exp(o(n))$ on this restricted family, allowing us to transfer the typical structure to unrestricted partitions.

The proof of Theorem~\ref{thm:fixedr} combines the estimate of Alon, Balogh, and Potapov~\cite{ABP} for $f_{0,r}(d)$ with Lemma~\ref{lem:layers}. We eliminate singletons by combining partitions of $2^r$ parallel copies of $Q_{d-r}$ with identical singleton sets, forming $r$-dimensional subcubes from corresponding singletons. The logarithmic loss is only $O(n)$ and hence does not affect the leading term. The same construction, together with the matching count of Asratian and Kuzjurin~\cite{AsratianKuzjurin}, implies the lower bound in Corollary~\ref{cor:alphabet}. The upper bound follows by induction, and a weighted form of the same argument shows that almost all vertices lie in parts whose dimensions maximize $r/q^r$ over $r\in\mathcal D$ with high probability.

\paragraph{Organization}
The rest of the paper is organized as follows. Section~\ref{sec:tools} provides auxiliary lemmas for counting matchings and constructing subcube partitions. Sections~\ref{sec:upper} and~\ref{sec:lower} establish the upper and lower bounds for $R_d$ using entropy methods and weighted square packings, respectively. In Section~\ref{sec:highdim}, we treat parts of dimension at least three and complete the proof of Theorem~\ref{thm:main}. In Section~\ref{sec:typical}, we establish the typical structure result, and in Section~\ref{sec:fixedr}, we count partitions into subcubes of a fixed dimension. The quantitative entropy estimate for labeled hypergraph matchings appears in \ref{app:entropy}, and \ref{app:consequences} proves the further counting consequences.

\section{Preliminaries}
\label{sec:tools}
Throughout this paper, all logarithms are natural unless otherwise specified. An $r$-uniform hypergraph is a hypergraph in which every edge contains exactly $r$ vertices. We also allow multihypergraphs, where distinct hyperedges may have the same vertex set. For a vertex $v$ of a multihypergraph $\mathcal H$, its \emph{degree} is $d_{\mathcal H}(v)=|\{e\in E(\mathcal H):v\in e\}|$. For distinct vertices $u,v$, their \emph{codegree} is $d_{\mathcal H}(u,v)=|\{e\in E(\mathcal H):u,v\in e\}|$. The maximum degree and maximum codegree are $\Delta(\mathcal H)=\max_v d_{\mathcal H}(v)$ and $\Delta_2(\mathcal H)=\max_{u\ne v}d_{\mathcal H}(u,v)$, respectively. 
For $A\subseteq V(Q_d)$, let $Q_d[A]$ denote the subgraph of $Q_d$ induced by $A$. For $X\subseteq V(Q_d)$, write $Q_d-X=Q_d[V(Q_d)\setminus X]$.

A \textit{matching} is a collection of pairwise vertex-disjoint hyperedges, and it is \emph{perfect} if it covers every vertex. We write $M(\mathcal H)$ for the number of perfect matchings of $\mathcal H$. Throughout, parallel hyperedges are counted with multiplicity, including when counting degrees, codegrees, and perfect matchings.

We use the convention $0\log0=0$ and write $h(x)=-x\log x-(1-x)\log(1-x)$ for the binary entropy function. Vertices of $Q_d$ are even or odd according to the parity of their coordinate sum. A set $A\subseteq V(Q_d)$ is \emph{balanced} if it contains equally many vertices of each parity. We write $Z_d(A)$ and $R_d(A)$ for the numbers of partitions of $A$ into parts of dimensions in $\{0,1,2\}$ and $\{1,2\}$, respectively. For a balanced set $A$, let $C_d(A,s)$ count the partitions of $A$ into edges and squares containing exactly $s$ squares. An empty set has exactly one partition. Implicit constants are absolute unless a dependence is indicated, and asymptotic statements concern $d\to\infty$.

We establish two auxiliary lemmas used in the lower-bound arguments. The first provides a matching count for bipartite graphs, while the second constructs higher-dimensional subcube partitions from partitions with a common singleton set.
For an $n\times n$ matrix $A=(a_{ij})$, its \emph{permanent} is defined by
\[
\operatorname{per}(A)=\sum_{\sigma\in S_n}\prod_{i=1}^n a_{i,\sigma(i)},
\]
where $S_n$ denotes the set of all permutations of $[n]$. We say that $A$ is \emph{doubly stochastic} if $a_{ij}\ge0$ for all $i,j\in[n]$ and every row and column of $A$ sums to $1$.

\begin{theorem}[van der Waerden's permanent theorem~\cite{Egorychev}]
\label{thm:van-der-waerden}
Let $A=(a_{ij})$ be an $n\times n$ doubly stochastic matrix. Then
\[
\operatorname{per}(A)\ge\frac{n!}{n^n},
\]
with equality if and only if $a_{ij}=1/n$ for all $i,j\in[n]$.
\end{theorem}

We begin with a regularization lemma for bipartite graphs. It provides a lower bound on the number of matchings while keeping the number of unmatched vertices small.

\begin{lemma}\label{lem:completion}
Let $H$ be a bipartite graph with $b$ vertices in each part and maximum degree at most $q$, where $q \ge 1$ is an integer. Set $L = bq - |E(H)|$ and $a = \lceil L/q \rceil$. Then $H$ contains at least
\begin{equation}\label{eq_matching_bound}
\left(\frac{q}{e}\right)^b \exp\bigl(-a(1 + \log q)\bigr)
\end{equation}
matchings that leave at most $a$ vertices uncovered in each part.
\end{lemma}
\begin{proof}
Add $a$ vertices to each part of $H$. For each original vertex $v$, add $q-d_H(v)$ edges joining $v$ to the new vertices in the opposite part. Since
$
\sum_{v\in A}(q-d_H(v))=L\le aq
$
for either part $A$ of $H$, these edges can be chosen so that every new vertex has degree at most $q$. We then add edges between the new vertices to obtain a $q$-regular bipartite multigraph $\widehat H$.

Let $A$ be the adjacency matrix of $\widehat H$, where each entry counts the number of edges between the corresponding vertices. Since $\widehat H$ is $q$-regular, $A/q$ is doubly stochastic. By Theorem~\ref{thm:van-der-waerden}, the number of perfect matchings in $\widehat H$, counted with edge multiplicity, is
\[
\operatorname{per}(A)
=q^{b+a}\operatorname{per}(A/q)
\ge q^{b+a}\frac{(b+a)!}{(b+a)^{b+a}}
\ge\left(\frac qe\right)^{b+a}.
\]

Let $P$ be a perfect matching of $\widehat H$, and let $M=P\cap E(H)$. Every vertex of $H$ not covered by $M$ is matched in $P$ to a new vertex in the opposite part. Since each part contains only $a$ new vertices, $M$ leaves at most $a$ vertices uncovered in each part.
Conversely, fix a matching $M$ of $H$. Any perfect matching $P$ of $\widehat H$ satisfying $P\cap E(H)=M$ is determined by the edges of $P$ incident with the $2a$ new vertices. Since each new vertex has degree $q$, there are at most $q^{2a}$ such perfect matchings. Therefore, the number of matchings in $H$ leaving at most $a$ vertices uncovered in each part is at least
\[
\frac{(q/e)^{b+a}}{q^{2a}}
=\left(\frac qe\right)^b
\exp\bigl(-a(1+\log q)\bigr).
\]
\end{proof}

A related coordinate-extension construction appears in Potapov \cite{PotapovClique} for perfect clique matchings. The following lemma gives a lower bound for the number of subcube partitions by combining partitions with the same singleton set. 
\begin{lemma}\label{lem:layers}
Let $k,r$ be positive integers and $\mathcal D\subseteq[k]$. Let $\mathcal A\subseteq\mathcal P_{\{0\}\cup\mathcal D}(k)$ be a nonempty family of subcube partitions of $Q_k$. For each $S\subseteq V(Q_k)$, let $a(S)$ be the number of partitions in $\mathcal A$ whose singleton parts are exactly $\{\{v\}:v\in S\}$, and let $K=|\{S:a(S)>0\}|$. Then
\begin{equation}\label{eq_gluing}
f_{\mathcal D\cup\{r\}}(k+r)
\ge\sum_S a(S)^{2^r}
\ge\frac{|\mathcal A|^{2^r}}{K^{2^r-1}}.
\end{equation}
\end{lemma}
\begin{proof}
Identify $Q_{k+r}$ with $Q_k\times Q_r$. Fix $S\subseteq V(Q_k)$ with $a(S)>0$. For each $y\in Q_r$, choose a partition $\mathcal P_y\in\mathcal A$ whose singleton parts are exactly $\{\{v\}:v\in S\}$. We form a partition of $Q_{k+r}$ by taking $C\times\{y\}$ for every positive-dimensional part $C\in\mathcal P_y$ and $\{v\}\times Q_r$ for every $v\in S$.

All parts have dimensions in $\mathcal D\cup\{r\}$. Moreover, the intersection of the resulting partition with each $Q_k\times\{y\}$ recovers $\mathcal P_y$. Thus distinct choices of the partitions $\mathcal P_y$ give distinct partitions of $Q_{k+r}$. Summing over $S$ proves the first inequality in \eqref{eq_gluing}.

Since $\sum_S a(S)=|\mathcal A|$, H\"older's inequality gives
$
|\mathcal A|^{2^r}
\le K^{2^r-1}\sum_S a(S)^{2^r},
$
which proves the second inequality.
\end{proof}
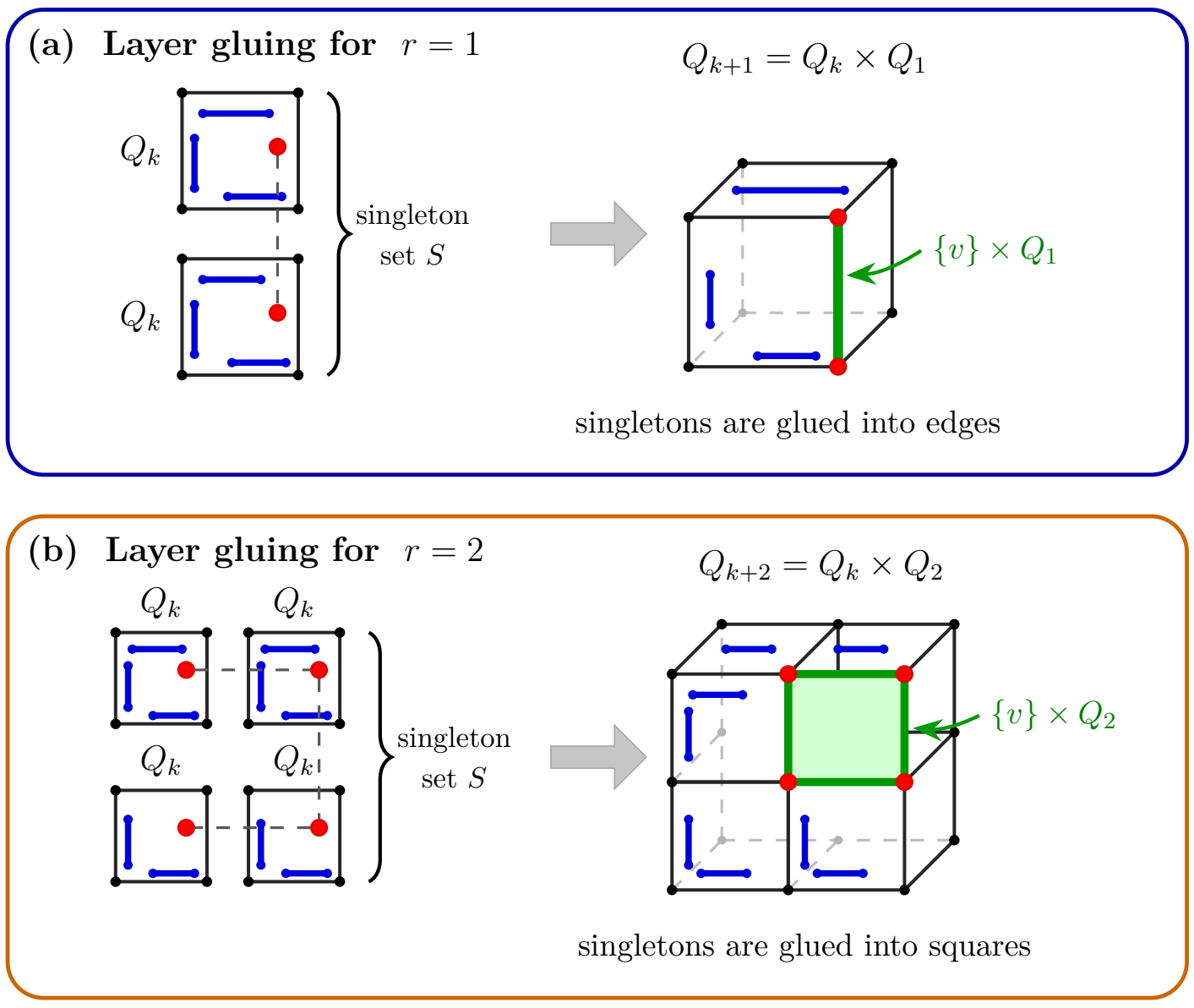
\begin{figure}[H]
\centering
\begin{tikzpicture}[
    scale=0.65, transform shape,  >=Stealth,
    cornerdot/.style={circle, fill=black, inner sep=0pt, minimum size=3.6pt},
    hiddendot/.style={circle, fill=gray!60, inner sep=0pt, minimum size=3pt},
    singleton/.style={circle, draw=red!90!black, fill=red, line width=0.6pt, inner sep=0pt, minimum size=5.2pt},
    blueedge/.style={draw=blue!85!black, line width=1.4pt},
    bluedot/.style={circle, fill=blue!85!black, inner sep=0pt, minimum size=3.2pt},
    greenedge/.style={draw=green!60!black, line width=2.2pt},
    greensquare/.style={fill=green!18, draw=green!60!black, line width=1.8pt},
    dashguide/.style={dashed, black!65, line width=0.6pt},
    cubeedge/.style={draw=black!85, line width=0.75pt},
    cubehidden/.style={draw=gray!50, dashed, line width=0.6pt}
]

\begin{scope}[shift={(0, 0)}]
    \draw[draw=blue!65!black, line width=0.9pt, rounded corners=8pt] (0, 0) rectangle (14.2, 5.6);
    
    \node[anchor=north west, inner sep=2pt] 
        at (0.15, 5.45) {\large\textbf{(a) \ Layer gluing for } $r = 1$};

    \draw[cubeedge] (2.1, 3.2) rectangle (3.5, 4.6);
    \node[cornerdot] at (2.1, 3.2) {}; \node[cornerdot] at (3.5, 3.2) {};
    \node[cornerdot] at (3.5, 4.6) {}; \node[cornerdot] at (2.1, 4.6) {};
    \node[left=3pt, font=\large] at (2.1, 3.9) {$Q_k$};
    
    \draw[blueedge] (2.35, 4.35) -- (3.15, 4.35);
    \node[bluedot] at (2.35, 4.35) {}; \node[bluedot] at (3.15, 4.35) {};
    \draw[blueedge] (2.25, 3.45) -- (2.25, 4.05);
    \node[bluedot] at (2.25, 3.45) {}; \node[bluedot] at (2.25, 4.05) {};
    \draw[blueedge] (2.65, 3.35) -- (3.30, 3.35);
    \node[bluedot] at (2.65, 3.35) {}; \node[bluedot] at (3.30, 3.35) {};
    \node[singleton] (red_top) at (3.25, 3.95) {};

    \draw[cubeedge] (2.1, 1.2) rectangle (3.5, 2.6);
    \node[cornerdot] at (2.1, 1.2) {}; \node[cornerdot] at (3.5, 1.2) {};
    \node[cornerdot] at (3.5, 2.6) {}; \node[cornerdot] at (2.1, 2.6) {};
    \node[left=3pt, font=\large] at (2.1, 1.9) {$Q_k$};
    
    \draw[blueedge] (2.35, 2.35) -- (3.05, 2.35);
    \node[bluedot] at (2.35, 2.35) {}; \node[bluedot] at (3.05, 2.35) {};
    \draw[blueedge] (2.25, 1.45) -- (2.25, 2.05);
    \node[bluedot] at (2.25, 1.45) {}; \node[bluedot] at (2.25, 2.05) {};
    \draw[blueedge] (2.70, 1.35) -- (3.35, 1.35);
    \node[bluedot] at (2.70, 1.35) {}; \node[bluedot] at (3.35, 1.35) {};
    \node[singleton] (red_bot) at (3.25, 1.95) {};

    \draw[dashguide] (red_top) -- (red_bot);

    \draw[decorate, decoration={brace, amplitude=5pt, mirror}, thick] (3.85, 1.2) -- (3.85, 4.6);
    \node[right=6pt, align=center, font=\small] at (3.85, 2.9) { singleton\\[2pt]set $S$};

    \node[single arrow, fill=gray!45, draw=gray!70, line width=0.3pt, 
          minimum height=1.15cm, minimum width=0.28cm] 
        at (7.05, 2.9) {};

    \node[font=\large] at (9.6, 5.0) {$Q_{k+1} = Q_k \times Q_1$};
    
    \coordinate (A1) at (8.2, 1.3); \coordinate (B1) at (10.0, 1.3);
    \coordinate (C1) at (10.0, 3.1); \coordinate (D1) at (8.2, 3.1);
    \coordinate (A2) at ($(A1)+(0.65, 0.65)$); \coordinate (B2) at ($(B1)+(0.65, 0.65)$);
    \coordinate (C2) at ($(C1)+(0.65, 0.65)$); \coordinate (D2) at ($(D1)+(0.65, 0.65)$);

    \draw[cubehidden] (A2) -- (B2); \draw[cubehidden] (A2) -- (D2); \draw[cubehidden] (A2) -- (A1);
    \node[hiddendot] at (A2) {};

    \draw[cubeedge] (A1) -- (B1) -- (B2) -- (C2) -- (D2) -- (D1) -- cycle;
    \draw[cubeedge] (D1) -- (C1) -- (C2);

    \draw[greenedge] (B1) -- (C1);

    \node[cornerdot] at (A1) {}; \node[cornerdot] at (D1) {};
    \node[cornerdot] at (B2) {}; \node[cornerdot] at (C2) {}; \node[cornerdot] at (D2) {};
    \node[singleton] at (B1) {}; \node[singleton] at (C1) {};

    \draw[blueedge] ($(D1)!0.5!(D2)+(0.25,0)$) -- ($(C1)!0.5!(C2)+(-0.25,0)$);
    \node[bluedot] at ($(D1)!0.5!(D2)+(0.25,0)$) {}; \node[bluedot] at ($(C1)!0.5!(C2)+(-0.25,0)$) {};
    \draw[blueedge] ($(A1)!0.4!(A2)+(0,0.25)$) -- ($(A1)!0.4!(A2)+(0,0.85)$);
    \node[bluedot] at ($(A1)!0.4!(A2)+(0,0.25)$) {}; \node[bluedot] at ($(A1)!0.4!(A2)+(0,0.85)$) {};
    \draw[blueedge] ($(A1)!0.2!(A2)+(0.7,0)$) -- ($(A1)!0.2!(A2)+(1.4,0)$);
    \node[bluedot] at ($(A1)!0.2!(A2)+(0.7,0)$) {}; \node[bluedot] at ($(A1)!0.2!(A2)+(1.4,0)$) {};

    \draw[->, >=Stealth, thick, green!60!black] (11.0, 2.7) to[bend left=15] (10.1, 2.4);
    \node[right, font=\normalsize\bfseries, text=green!50!black] at (11.0, 2.7) {$\{v\} \times Q_1$};
    \node[font=\normalsize] at (9.4, 0.6) {singletons are glued into edges};
\end{scope}

\begin{scope}[shift={(0, -6.3)}]
    \draw[draw=orange!80!black, line width=0.9pt, rounded corners=8pt] (0, 0) rectangle (14.2, 5.8);
    
    \node[anchor=north west, inner sep=2pt] 
        at (0.15, 5.65) {\large\textbf{(b) \ Layer gluing for } $r = 2$};

    \draw[cubeedge] (1.3, 3.3) rectangle (2.4, 4.4);
    \node[cornerdot] at (1.3, 3.3) {}; \node[cornerdot] at (2.4, 3.3) {};
    \node[cornerdot] at (2.4, 4.4) {}; \node[cornerdot] at (1.3, 4.4) {};
    \node[above=1pt, font=\large] at (1.85, 4.4) {$Q_k$};
    \draw[blueedge] (1.5, 4.2) -- (2.1, 4.2); \node[bluedot] at (1.5, 4.2) {}; \node[bluedot] at (2.1, 4.2) {};
    \draw[blueedge] (1.45, 3.5) -- (1.45, 4.0); \node[bluedot] at (1.45, 3.5) {}; \node[bluedot] at (1.45, 4.0) {};
    \draw[blueedge] (1.75, 3.4) -- (2.25, 3.4); \node[bluedot] at (1.75, 3.4) {}; \node[bluedot] at (2.25, 3.4) {};
    \node[singleton] (s_tl) at (2.15, 3.95) {};

    \draw[cubeedge] (2.9, 3.3) rectangle (4.0, 4.4);
    \node[cornerdot] at (2.9, 3.3) {}; \node[cornerdot] at (4.0, 3.3) {};
    \node[cornerdot] at (4.0, 4.4) {}; \node[cornerdot] at (2.9, 4.4) {};
    \node[above=1pt, font=\large] at (3.45, 4.4) {$Q_k$};
    \draw[blueedge] (3.1, 4.2) -- (3.7, 4.2); \node[bluedot] at (3.1, 4.2) {}; \node[bluedot] at (3.7, 4.2) {};
    \draw[blueedge] (3.05, 3.5) -- (3.05, 4.0); \node[bluedot] at (3.05, 3.5) {}; \node[bluedot] at (3.05, 4.0) {};
    \draw[blueedge] (3.35, 3.4) -- (3.85, 3.4); \node[bluedot] at (3.35, 3.4) {}; \node[bluedot] at (3.85, 3.4) {};
    \node[singleton] (s_tr) at (3.75, 3.95) {};

    \draw[cubeedge] (1.3, 1.4) rectangle (2.4, 2.5);
    \node[cornerdot] at (1.3, 1.4) {}; \node[cornerdot] at (2.4, 1.4) {};
    \node[cornerdot] at (2.4, 2.5) {}; \node[cornerdot] at (1.3, 2.5) {};
    \node[above=1pt, font=\large] at (1.85, 2.5) {$Q_k$};
    \draw[blueedge] (1.45, 1.6) -- (1.45, 2.15); \node[bluedot] at (1.45, 1.6) {}; \node[bluedot] at (1.45, 2.15) {};
    \draw[blueedge] (1.75, 1.5) -- (2.25, 1.5); \node[bluedot] at (1.75, 1.5) {}; \node[bluedot] at (2.25, 1.5) {};
    \node[singleton] (s_bl) at (2.15, 2.05) {};

    \draw[cubeedge] (2.9, 1.4) rectangle (4.0, 2.5);
    \node[cornerdot] at (2.9, 1.4) {}; \node[cornerdot] at (4.0, 1.4) {};
    \node[cornerdot] at (4.0, 2.5) {}; \node[cornerdot] at (2.9, 2.5) {};
    \node[above=1pt, font=\large] at (3.45, 2.5) {$Q_k$};
    \draw[blueedge] (3.05, 1.6) -- (3.05, 2.1); \node[bluedot] at (3.05, 1.6) {}; \node[bluedot] at (3.05, 2.1) {};
    \draw[blueedge] (3.35, 1.5) -- (3.85, 1.5); \node[bluedot] at (3.35, 1.5) {}; \node[bluedot] at (3.85, 1.5) {};
    \node[singleton] (s_br) at (3.75, 2.05) {};

    \draw[dashguide] (s_tl) -- (s_tr) -- (s_br) -- (s_bl) -- cycle;

    \draw[decorate, decoration={brace, amplitude=5pt, mirror}, thick] (4.35, 1.4) -- (4.35, 4.4);
    \node[right=6pt, align=center, font=\small] at (4.35, 2.9) {singleton\\[2pt]set $S$};

    \node[single arrow, fill=gray!45, draw=gray!70, line width=0.3pt, 
          minimum height=1.15cm, minimum width=0.28cm] 
        at (7.05, 2.9) {};

    \node[font=\large] at (9.8, 5.2) {$Q_{k+2} = Q_k \times Q_2$};

    \def\xO{8.0} \def\xM{9.4} \def\xR{10.8}
    \def\yB{1.3} \def\yM{2.6} \def\yT{3.9}
    \def\dox{0.6} \def\doy{0.6}

    \draw[cubehidden] (\xO+\dox, \yB+\doy) -- (\xR+\dox, \yB+\doy);
    \draw[cubehidden] (\xO+\dox, \yB+\doy) -- (\xO+\dox, \yT+\doy);
    \draw[cubehidden] (\xO, \yB) -- (\xO+\dox, \yB+\doy);
    \draw[cubehidden] (\xM, \yB) -- (\xM+\dox, \yB+\doy);
    \draw[cubehidden] (\xO, \yM) -- (\xO+\dox, \yM+\doy);
    \node[hiddendot] at (\xO+\dox, \yB+\doy) {};
    \node[hiddendot] at (\xM+\dox, \yB+\doy) {};
    \node[hiddendot] at (\xO+\dox, \yM+\doy) {};

    \draw[cubeedge] (\xO+\dox, \yT+\doy) -- (\xR+\dox, \yT+\doy) -- (\xR+\dox, \yB+\doy);
    \draw[cubeedge] (\xO, \yT) -- (\xO+\dox, \yT+\doy);
    \draw[cubeedge] (\xM, \yT) -- (\xM+\dox, \yT+\doy);
    \draw[cubeedge] (\xR, \yT) -- (\xR+\dox, \yT+\doy);
    \draw[cubeedge] (\xR, \yM) -- (\xR+\dox, \yM+\doy);
    \draw[cubeedge] (\xR, \yB) -- (\xR+\dox, \yB+\doy);
    \draw[cubeedge] (\xM+\dox, \yT+\doy) -- (\xM+\dox, \yM+\doy) -- (\xR+\dox, \yM+\doy);

    \draw[cubeedge] (\xO, \yM) rectangle (\xM, \yT);
    \draw[cubeedge] (\xO, \yB) rectangle (\xM, \yM);
    \draw[cubeedge] (\xM, \yB) rectangle (\xR, \yM);

    \filldraw[greensquare] (\xM, \yM) rectangle (\xR, \yT);

    \draw[blueedge] (\xO+0.25, \yT-0.25) -- (\xO+0.85, \yT-0.25);
    \node[bluedot] at (\xO+0.25, \yT-0.25) {}; \node[bluedot] at (\xO+0.85, \yT-0.25) {};
    \draw[blueedge] (\xO+0.2, \yM+0.3) -- (\xO+0.2, \yM+0.85);
    \node[bluedot] at (\xO+0.2, \yM+0.3) {}; \node[bluedot] at (\xO+0.2, \yM+0.85) {};
    
    \draw[blueedge] (\xO+0.2, \yB+0.3) -- (\xO+0.2, \yB+0.85);
    \node[bluedot] at (\xO+0.2, \yB+0.3) {}; \node[bluedot] at (\xO+0.2, \yB+0.85) {};
    \draw[blueedge] (\xO+0.35, \yB+0.2) -- (\xO+0.9, \yB+0.2);
    \node[bluedot] at (\xO+0.35, \yB+0.2) {}; \node[bluedot] at (\xO+0.9, \yB+0.2) {};
    
    \draw[blueedge] (\xM+0.2, \yB+0.3) -- (\xM+0.2, \yB+0.85);
    \node[bluedot] at (\xM+0.2, \yB+0.3) {}; \node[bluedot] at (\xM+0.2, \yB+0.85) {};
    \draw[blueedge] (\xM+0.35, \yB+0.2) -- (\xM+0.9, \yB+0.2);
    \node[bluedot] at (\xM+0.35, \yB+0.2) {}; \node[bluedot] at (\xM+0.9, \yB+0.2) {};

    \draw[blueedge] (\xO+0.35+\dox*0.5, \yT+\doy*0.5) -- (\xO+0.9+\dox*0.5, \yT+\doy*0.5);
    \node[bluedot] at (\xO+0.35+\dox*0.5, \yT+\doy*0.5) {}; \node[bluedot] at (\xO+0.9+\dox*0.5, \yT+\doy*0.5) {};
    \draw[blueedge] (\xM+0.3+\dox*0.5, \yT+\doy*0.5) -- (\xM+0.85+\dox*0.5, \yT+\doy*0.5);
    \node[bluedot] at (\xM+0.3+\dox*0.5, \yT+\doy*0.5) {}; \node[bluedot] at (\xM+0.85+\dox*0.5, \yT+\doy*0.5) {};

    \node[cornerdot] at (\xO, \yB) {}; \node[cornerdot] at (\xM, \yB) {}; \node[cornerdot] at (\xR, \yB) {};
    \node[cornerdot] at (\xO, \yM) {}; 
    \node[cornerdot] at (\xO, \yT) {}; \node[cornerdot] at (\xO+\dox, \yT+\doy) {};
    \node[cornerdot] at (\xM+\dox, \yT+\doy) {}; \node[cornerdot] at (\xR+\dox, \yT+\doy) {};
    \node[cornerdot] at (\xR+\dox, \yM+\doy) {}; \node[cornerdot] at (\xR+\dox, \yB+\doy) {};

    \node[singleton] at (\xM, \yM) {};
    \node[singleton] at (\xR, \yM) {};
    \node[singleton] at (\xR, \yT) {};
    \node[singleton] at (\xM, \yT) {};

    \draw[->, >=Stealth, thick, green!60!black] (11.7, 3.4) to[bend left=15] (10.9, 3.25);
    \node[right, font=\normalsize\bfseries, text=green!50!black] at (11.7, 3.4) {$\{v\} \times Q_2$};
    \node[font=\normalsize] at (9.6, 0.6) {singletons are glued into squares};
\end{scope}

\end{tikzpicture}
\caption{Illustration of proof for subcube partitions (Lemma~\ref{lem:layers}). (a) For $r=1$, parallel layers $Q_k$ sharing a common singleton set $S$ glue corresponding singleton vertices into edge parts $\{v\}\times Q_1$. (b) For $r=2$, four parallel layers sharing $S$ glue corresponding singletons into square parts $\{v\}\times Q_2$, eliminating uncovered defects.}
\label{fig:layer_gluing_dual}
\end{figure}


\section{Uniform upper bounds on edge and square partitions}\label{sec:upper}

\subsection{Directional encodings}
We use the encoding of Alon, Balogh, and Potapov~\cite[proof of Proposition~1.6]{ABP} in the following form.
\begin{figure}[H]
\centering
\begin{tikzpicture}[
    scale=0.95,
    vertex/.style={circle, draw=black!80, fill=white, inner sep=0pt, minimum size=7pt, font=\scriptsize},
    evenv/.style={circle, draw=black!80, fill=black!70, inner sep=0pt, minimum size=7pt},
    arrow/.style={-{Stealth[length=2.5mm, width=1.5mm]}, thick, blue!80!black},
    edgepart/.style={very thick, teal!80!black},
    hyperblock/.style={draw=orange!80!black, dashed, rounded corners=8pt, fill=orange!8, fill opacity=0.4, line width=1pt}
]

\begin{scope}[shift={(0,0)}]
    \node at (1.5, 3.4) {\textbf{Directional Encoding}};
    
    \node[evenv, label=below:{\footnotesize even}] (e1) at (0, 1.8) {};
    \node[vertex, label=below:{\footnotesize odd}] (o1) at (1.5, 1.8) {};
    \draw[arrow] (e1) -- node[above, font=\scriptsize] {1 arrow $\to$ edge} (o1);
    
    \node[evenv] (sq_e1) at (0, 0) {};
    \node[vertex] (sq_o1) at (1.5, 0) {};
    \node[evenv] (sq_e2) at (1.5, -1.5) {};
    \node[vertex] (sq_o2) at (0, -1.5) {};
    
    \draw[gray!40, thin] (sq_e1) -- (sq_o2) -- (sq_e2);
    \draw[arrow] (sq_e1) -- (sq_o1);
    \draw[arrow] (sq_e2) -- (sq_o1);
    \node at (0.75, -0.75) {\scriptsize Square};
    \node[above, font=\scriptsize, text=blue!80!black] at (1.5, 0.1) {2 arrows $\to$ square};
\end{scope}

\draw[gray!30, thick] (3.8, -1.8) -- (3.8, 3.5);

\begin{scope}[shift={(5.2,0)}]
    \node at (3.0, 3.4) {\textbf{Embedding into 4-Uniform Hypergraph}};
    
    \begin{scope}[shift={(0,1.2)}]
        \draw[hyperblock] (-0.3, -0.4) rectangle (4.5, 1.0);
        \node[evenv] (a1) at (0.2, 0.3) {};
        \node[vertex] (b1) at (1.4, 0.3) {};
        \draw[edgepart] (a1) -- node[above, font=\tiny] {edge} (b1);
        
        \node[evenv] (a2) at (2.8, 0.3) {};
        \node[vertex] (b2) at (4.0, 0.3) {};
        \draw[edgepart] (a2) -- node[above, font=\tiny] {edge} (b2);
        
        \node[right, font=\scriptsize, text=orange!90!black] at (4.6, 0.3) {Two disjoint edges ($2+2$ vertices)};
    \end{scope}
    
    \begin{scope}[shift={(1.0,-1.5)}]
        \draw[hyperblock] (-0.4, -0.3) rectangle (2.6, 1.7);
        \node[evenv] (s1) at (0, 1.3) {};
        \node[vertex] (s2) at (2.2, 1.3) {};
        \node[vertex] (s3) at (0, 0.1) {};
        \node[evenv] (s4) at (2.2, 0.1) {};
        \draw[purple!80!black, thick] (s1) -- (s2) -- (s4) -- (s3) -- cycle;
        \node at (1.1, 0.7) {\scriptsize One square};
        
        \node[right, font=\scriptsize, text=orange!90!black] at (3.6, 0.7) {One square ($4$ vertices, weight $\lfloor qb\rfloor$)};
    \end{scope}
\end{scope}

\end{tikzpicture}
\caption{The two constructions in Section~\ref{sec:upper}. Left shows the directional encoding where arrows identify edges and squares. Right shows how edges and squares become uniform blocks of size four.}
\label{fig_section3_idea}
\end{figure}
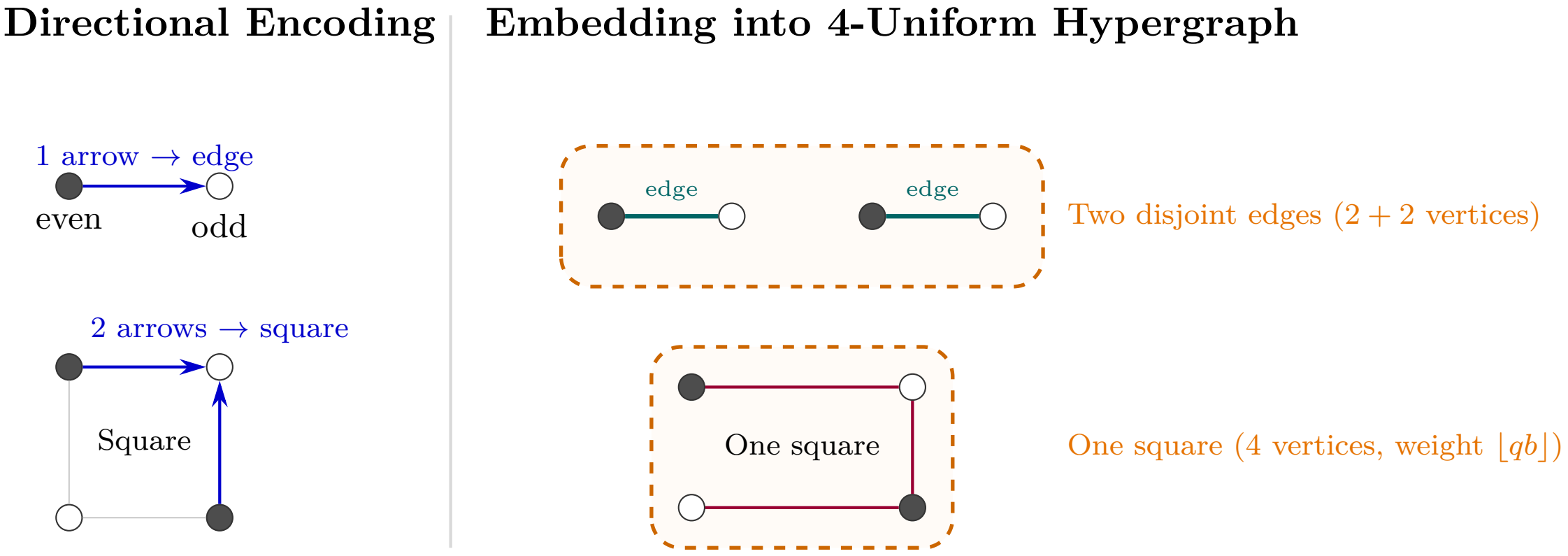
\begin{lemma}\label{lem:direction}
Let $A\subseteq V(Q_d)$ be a balanced subset with $b$ vertices of each parity. Then $R_d(A)\le d^b$. Furthermore, if $Z_{d,t}$ counts partitions in $\mathcal P_{\{0,1,2\}}(d)$ with $t$ singletons of each parity, then
\begin{equation}\label{Zdt}
Z_{d,t}\le\binom nt d^{n-t}.    
\end{equation}
\end{lemma}

\begin{proof}
Let $v_1,\ldots,v_b$ be the even vertices of $A$ in a fixed order. For each partition $\mathcal P$ counted by $R_d(A)$, we associate a sequence $(s_1,\ldots,s_b)\in[d]^b$ as follows. If $v_i$ belongs to a part $C$, let $u$ be the lexicographically first odd vertex of $C$, and let $s_i$ be the coordinate in which $v_i$ and $u$ differ. This is well-defined since every part has dimension one or two.

The sequence uniquely determines $\mathcal P$. Indeed, each $s_i$ specifies an odd neighbor of $v_i$. An odd vertex specified once determines an edge, while an odd vertex specified twice determines a square, with its two coordinate directions given by the corresponding entries of the sequence. Thus $R_d(A)\le d^b$.

For \eqref{Zdt}, first choose the $t$ even vertices that form singleton parts. The remaining $n-t$ even vertices can be encoded by a sequence over $[d]$ as above. This sequence determines all parts of positive dimension, and every remaining vertex forms a singleton part. Hence
$
Z_{d,t}\le\binom nt d^{n-t}.
$
\end{proof}

\subsection{Entropy bounds from hypergraph matchings}
We estimate the number of edge--square partitions with a prescribed number of squares. For $q>0$ and $0\le x\le1/2$, define
\begin{equation}\label{eq:psi}
\Psi_q(x)=\frac12\log(1+q/2)-x-\frac{1-2x}{2}\log(1-2x)-x\log q.
\end{equation}
Here $x$ represents the number of squares divided by the size of each parity class, while $q$ is an auxiliary weighting parameter. The following estimate identifies $\Psi_q(x)$ as the correction to the leading exponent.

The following proposition bounds the number of edge--square partitions with a prescribed number of squares, uniformly over balanced subsets of $Q_d$.

\begin{proposition}\label{prop:weighted}
Fix $q>0$. For all sufficiently large $d$, every balanced set
$A\subseteq V(Q_d)$ with $b\ge 2d$ vertices of each parity and
every integer $0\le s\le\lfloor b/2\rfloor$ satisfy
\begin{equation}\label{eq:weighted}
C_d(A,s)\le
\exp\left(
b\left(\log d-1+\Psi_q(s/b)\right)
+O_q(bd^{-1/3}+\log b)
\right).
\end{equation}
The error term is uniform over $A$ and $s$.
In particular,
\begin{equation}\label{eq:densitybound}
C_d(A,s)\le
\exp\left(
b(\log d-1+\gamma)
-\frac{(s-\alpha b)^2}{b}
+O(bd^{-1/3}+\log b)
\right),
\end{equation}
uniformly over the same choices of $A$ and $s$.
\end{proposition}

\begin{proof}
We begin with the case of even $b$. Define a labeled $4$-uniform multihypergraph $\mathcal H$ on $A$ as follows. For each unordered pair of disjoint edges of $Q_d[A]$, we include a hyperedge labeled by these two edges. For each square contained in $A$, include $\lfloor qb\rfloor$ distinguishable copies of its vertex set, which is positive for large $d$. Hyperedges with the same vertex set but different labels are counted separately.

The graph $Q_d[A]$ contains at most $bd$ edges and has maximum degree at most $d$.
Thus, each vertex belongs to at most
\(
K = bd^2(1 + \f{q}{2})
\)
labeled hyperedges.
Now take two distinct vertices in $A$.
Pairs of edges contain both vertices in at most $(bd + d^2)$ ways, while squares contain both vertices in at most $\lfloor qb\rfloor(d-1)$ ways.
Since $b \ge d$, the maximum codegree satisfies $\Delta_2(\mathcal{H}) = O_q(bd)$.

By the entropy bound in Lemma~\ref{lem:entropy} with hyperedge size four and ratio $\delta = O_q(d^{-1})$, the number $M(\mathcal{H})$ of labeled perfect matchings satisfies
\begin{equation}\label{eq:weightedPM}
M(\mathcal{H}) \le \left(\frac{b d^2 (1 + \f{q}{2})}{e^3}\right)^{b/2} \exp\bigl(O_q(b d^{-1/3})\bigr).
\end{equation}

Now consider any partition of $A$ containing $s$ squares and $b - 2s$ edges.
We can lift this partition to labeled perfect matchings of $\mathcal{H}$.
To do so, group the $b - 2s$ edges into disjoint pairs in $(b - 2s - 1)!!$ ways, where $(-1)!! = 1$.
Next, assign one of the $\lfloor qb\rfloor$ labels to each of the $s$ squares, giving $\lfloor qb\rfloor^s$ choices.
Summing over all possible square counts yields
\begin{equation}\label{eq:pairing}
M(\mathcal{H}) = \sum_{j=0}^{b/2} C_d(A,j) (b - 2j - 1)!! \, \lfloor qb\rfloor^j.
\end{equation}
Each labeled perfect matching determines the partition, the edge pairs, and the square labels uniquely.
Write $u = 1 - \f{2s}{b}$.
By the Stirling approximation, uniformly for all $s$ including $b - 2s = 0$,
\begin{equation}\label{eq:weightStirling}
\log\bigl((b - 2s - 1)!! \, \lfloor qb\rfloor^s\bigr) = \frac{b}{2}\log b + \frac{bu}{2}\log u - \frac{bu}{2} + s\log q + O_q(\log b).
\end{equation}
Rounding \(qb\) down to an integer changes this quantity by at most $O_q(1)$.
Dividing the bound on $M(\mathcal{H})$ by the term for index $s$ gives the result for even $b$.

Next assume that $b \ge 2d$ is odd.
Because $(b - 2s)$ is odd, every partition in this family must contain at least one edge.
Deleting an edge gives
\begin{equation}\label{eq:odddelete}
C_d(A,s) \le \sum_{e \in E(Q_d[A])} C_d(A \setminus e, s).
\end{equation}
Each set $A \setminus e$ has $(b - 1) \ge 2d$ vertices of each parity, which is even. The derivative of $u\log u$ is unbounded at zero. However, for $u,v\in[0,1]$ with $|u-v|\le 1/b$, we have $|u\log u-v\log v|=O((\log b)/b)$. Since the arguments differ by at most $1/b$, this gives a change of $O_q((\log b)/b)$ in $\Psi_q$.
Replacing $b - 1$ with $b$ in the exponent changes the value by $O_q(\log b + \log d)$.
Since there are at most $bd$ edges in the sum, taking the logarithm adds another $O(\log b)$ error term, which proves~\eqref{eq:weighted} for odd $b$.
Taking $q=p$, we have $\Psi_p(\alpha)=\gamma$,
$\Psi_p'(\alpha)=0$, and
$\Psi_p''(x)=-2/(1-2x)\le-2$ for $0\le x<1/2$.
Consequently,
$\Psi_p(x)\le\gamma-(x-\alpha)^2$ for $0\le x\le1/2$.
Substituting this into~\eqref{eq:weighted}
gives~\eqref{eq:densitybound}.
\end{proof}

\begin{proposition}\label{prop:subsets}
For every subset $A \subseteq V(Q_d)$ with $m = |A|/2$,
\begin{equation}\label{eq:subsets}
Z_d(A) \le \exp\left(m(\log d - 1 + \gamma) + O(n d^{-1/3})\right),
\end{equation}
where the error term is uniform over all choices of $A$.
\end{proposition}

\begin{proof}
Let $A'$ be a balanced subset with $b$ vertices of each parity.
If $b < 2d$, Lemma~\ref{lem:direction} gives $R_d(A') \le d^b$.
If $b \ge 2d$, summing the estimate from Proposition~\ref{prop:weighted} over all $s$ gives the same upper bound.
Therefore,
$R_d(A') \le \exp\left(b(\log d - 1 + \gamma) + O(n d^{-1/3})\right)$,
using $b \le n$ and $d + \log n = O(n d^{-1/3})$.
This also holds when $R_d(A') = 0$.

Now let $A$ be an arbitrary subset.
Deleting all singletons from a partition counted by $Z_d(A)$ leaves a balanced subset $A'$ of size $2b$.
There are at most $\binom{2m}{2m-2b}$ ways to choose the deleted vertices.
Writing $a_d = d e^{\gamma - 1}$, we apply the bound on $R_d(A')$ to obtain
\begin{equation}\label{eq:singletonSum}
Z_d(A) \le \exp\bigl(O(n d^{-1/3})\bigr) \sum_{0 \le b \le \lfloor m \rfloor} \binom{2m}{2m-2b} a_d^b \le \exp\bigl(O(n d^{-1/3})\bigr) a_d^m (1 + a_d^{-1/2})^{2m}.
\end{equation}
Here $2m$ is an integer even when $m$ is not, and the last bound includes the missing parities in the binomial expansion.
Because $2m \log(1 + a_d^{-1/2}) = O(n d^{-1/2})$, this finishes the proof.
\end{proof}

\section{The lower bound via weighted square packings}\label{sec:lower}

A \emph{square packing} is a collection $B$ of pairwise vertex-disjoint squares of $Q_d$. Write $V(B)$ for the union of their vertex sets. The \emph{residual graph} of $B$ is the induced subgraph $Q_d-V(B)$.

The deletion recursion used below is related to the correlation-decay approach to counting independent sets and matchings~\cite{Weitz,BayatiEtAl,SongYinZhao}. We use it here to obtain uniform asymptotic vacancy estimates for square packings.

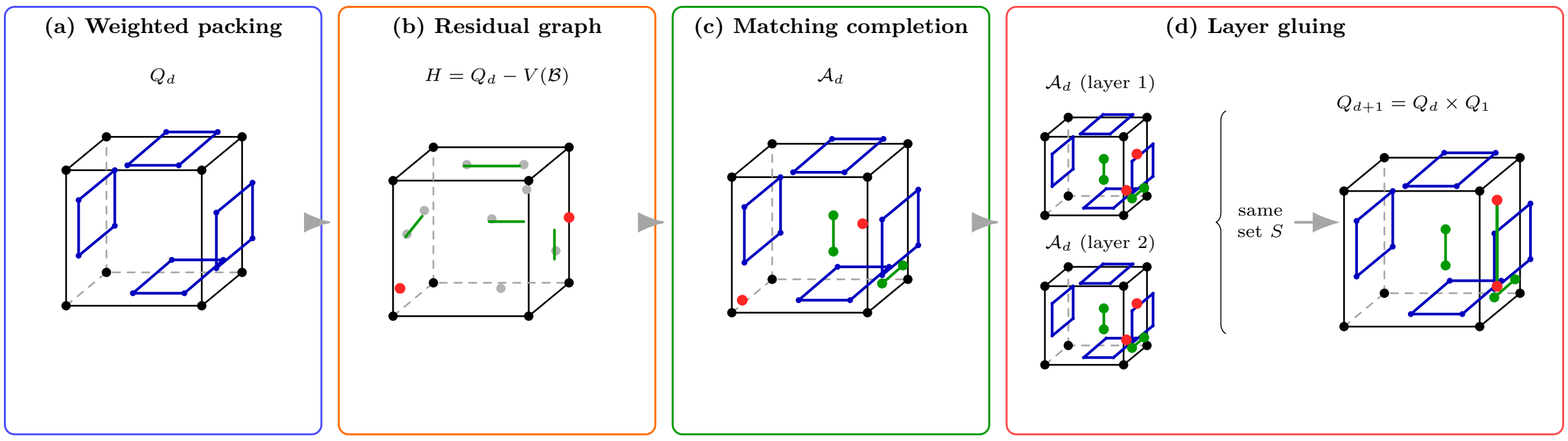
\begin{figure}[H]
\centering
\resizebox{\textwidth}{!}{%
\begin{tikzpicture}[x=1cm,y=1cm,line cap=round,line join=round]

\tikzset{
  panelblue/.style={draw=blue!70, rounded corners=0.14cm, line width=0.8pt},
  panelorange/.style={draw=orange!85!red, rounded corners=0.14cm, line width=0.8pt},
  panelgreen/.style={draw=green!60!black, rounded corners=0.14cm, line width=0.8pt},
  panelred/.style={draw=red!70, rounded corners=0.14cm, line width=0.8pt},
  bigarrow/.style={-{Latex[length=4mm,width=3mm]}, line width=1.1pt, draw=gray!70},
  cubeline/.style={draw=black, line width=0.7pt},
  hidden/.style={draw=gray!70, dashed, line width=0.7pt},
  bluepart/.style={draw=blue!75!black, line width=1.1pt},
  greenpart/.style={draw=green!60!black, line width=1.1pt},
  blackpt/.style={circle, fill=black, inner sep=1.35pt},
  redpt/.style={circle, fill=red!85, inner sep=1.55pt},
  greenpt/.style={circle, fill=green!60!black, inner sep=1.45pt},
  graypt/.style={circle, fill=gray!60, inner sep=1.35pt},
  ttitle/.style={font=\bfseries\fontsize{8.8}{9.8}\selectfont, align=center},
  note/.style={font=\fontsize{7.4}{8.6}\selectfont, align=center},
}

\newcommand{\CubeFrame}{
  \coordinate (A) at (0.00,0.00);
  \coordinate (B) at (1.95,0.00);
  \coordinate (C) at (1.95,1.95);
  \coordinate (D) at (0.00,1.95);
  \coordinate (E) at (0.58,0.48);
  \coordinate (F) at (2.53,0.48);
  \coordinate (G) at (2.53,2.43);
  \coordinate (H) at (0.58,2.43);
  \draw[cubeline] (A)--(B)--(C)--(D)--cycle;
  \draw[cubeline] (D)--(H)--(G)--(C);
  \draw[cubeline] (B)--(F)--(G);
  \draw[hidden] (A)--(E)--(F);
  \draw[hidden] (E)--(H);
  \foreach \P in {A,B,C,D,E,F,G,H}{
    \node[blackpt] at (\P) {};
  }
}

\newcommand{\BlueSquares}{
  \draw[bluepart] (0.88,2.02)--(1.62,2.02)--(2.18,2.50)--(1.44,2.50)--cycle;
  \foreach \P in {(0.88,2.02),(1.62,2.02),(2.18,2.50),(1.44,2.50)} \fill[blue!75!black] \P circle (1.2pt);
  \draw[bluepart] (0.18,0.72)--(0.18,1.52)--(0.70,1.95)--(0.70,1.15)--cycle;
  \foreach \P in {(0.18,0.72),(0.18,1.52),(0.70,1.95),(0.70,1.15)} \fill[blue!75!black] \P circle (1.2pt);
  \draw[bluepart] (2.16,0.54)--(2.16,1.34)--(2.68,1.77)--(2.68,0.97)--cycle;
  \foreach \P in {(2.16,0.54),(2.16,1.34),(2.68,1.77),(2.68,0.97)} \fill[blue!75!black] \P circle (1.2pt);
  \draw[bluepart] (0.96,0.18)--(1.70,0.18)--(2.26,0.66)--(1.52,0.66)--cycle;
  \foreach \P in {(0.96,0.18),(1.70,0.18),(2.26,0.66),(1.52,0.66)} \fill[blue!75!black] \P circle (1.2pt);
}

\newcommand{\ResidualContent}{
  \node[graypt] at (0.20,1.18) {};
  \node[graypt] at (0.45,1.52) {};
  \node[graypt] at (1.42,1.40) {};
  \node[graypt] at (1.92,1.82) {};
  \node[graypt] at (1.06,2.18) {};
  \node[graypt] at (1.88,2.18) {};
  \node[graypt] at (2.34,0.94) {};
  \node[graypt] at (1.55,0.40) {};
  \draw[greenpart] (0.18,1.14)--(0.42,1.44);
  \draw[greenpart] (1.02,2.16)--(1.82,2.16);
  \draw[greenpart] (1.38,1.36)--(1.88,1.36);
  \draw[greenpart] (2.32,0.82)--(2.32,1.24);
  \node[redpt] at (2.53,1.42) {};
  \node[redpt] at (0.10,0.40) {};
}

\newcommand{\AlmostContent}{
  \BlueSquares
  \draw[greenpart] (1.46,0.88)--(1.46,1.40);
  \node[greenpt] at (1.46,0.88) {};
  \node[greenpt] at (1.46,1.40) {};
  \draw[greenpart] (2.16,0.42)--(2.46,0.68);
  \node[greenpt] at (2.16,0.42) {};
  \node[greenpt] at (2.46,0.68) {};
  \node[redpt] at (0.15,0.18) {};
  \node[redpt] at (1.88,1.28) {};
}

\newcommand{\LayerCube}{
  \CubeFrame
  \BlueSquares
  \draw[greenpart] (1.46,0.88)--(1.46,1.40);
  \node[greenpt] at (1.46,0.88) {};
  \node[greenpt] at (1.46,1.40) {};
  \draw[greenpart] (2.16,0.42)--(2.46,0.68);
  \node[greenpt] at (2.16,0.42) {};
  \node[greenpt] at (2.46,0.68) {};
  \node[redpt] at (2.28,1.52) {};
  \node[redpt] at (2.02,0.62) {};
}

\newcommand{\GluedCube}{
  \CubeFrame
  \BlueSquares
  \draw[greenpart] (1.46,0.88)--(1.46,1.40);
  \node[greenpt] at (1.46,0.88) {};
  \node[greenpt] at (1.46,1.40) {};
  \draw[greenpart] (2.16,0.42)--(2.46,0.68);
  \node[greenpt] at (2.16,0.42) {};
  \node[greenpt] at (2.46,0.68) {};
  \draw[greenpart, line width=1.3pt] (2.20,0.58)--(2.20,1.82);
  \node[redpt] at (2.20,0.58) {};
  \node[redpt] at (2.20,1.82) {};
}

\def\W{4.55}     
\def\H{6.15}

\def\xA{0}
\def\xB{4.80}
\def\xC{9.60}
\def\xD{14.40}

\begin{scope}[shift={(\xA,0)}]
  \draw[panelblue] (0,0) rectangle (\W,\H);
  \node[ttitle] at (\W/2,\H-0.30) {(a) Weighted packing};

  \node[note] at (\W/2,5.15) {$Q_d$};

  \begin{scope}[shift={(0.88,1.85)}]
    \CubeFrame
    \BlueSquares
  \end{scope}
\end{scope}

\draw[bigarrow] (\xA+\W+0.10,3.05) -- (\xB-0.10,3.05);

\begin{scope}[shift={(\xB,0)}]
  \draw[panelorange] (0,0) rectangle (\W,\H);
  \node[ttitle] at (\W/2,\H-0.30) {(b) Residual graph};

  \node[note] at (\W/2,5.15) {$H=Q_d-V(\mathcal B)$};

  \begin{scope}[shift={(0.78,1.70)}]
    \CubeFrame
    \ResidualContent
  \end{scope}
\end{scope}

\draw[bigarrow] (\xB+\W+0.10,3.05) -- (\xC-0.10,3.05);

\begin{scope}[shift={(\xC,0)}]
  \draw[panelgreen] (0,0) rectangle (\W,\H);
  \node[ttitle] at (\W/2,\H-0.30) {(c) Matching completion};

  \node[note] at (\W/2,5.15) {$\mathcal A_d$};

  \begin{scope}[shift={(0.85,1.75)}]
    \CubeFrame
    \AlmostContent
  \end{scope}
\end{scope}

\draw[bigarrow] (\xC+\W+0.10,3.05) -- (\xD-0.10,3.05);

\begin{scope}[shift={(\xD,0)}]
  \draw[panelred] (0,0) rectangle (8,\H);
  \node[ttitle] at (3.575,\H-0.30) {(d) Layer gluing};

  \node[note] at (1.35,5.05) {$\mathcal A_d$ (layer 1)};
  \begin{scope}[shift={(0.55,3.15)}, scale=0.58]
    \LayerCube
  \end{scope}

  \node[note] at (1.35,2.75) {$\mathcal A_d$ (layer 2)};
  \begin{scope}[shift={(0.55,1.0)}, scale=0.58]
    \LayerCube
  \end{scope}

  \draw[decorate,decoration={brace,amplitude=4pt}] (3.15,1.45) -- (3.15,4.65);
  \node[note] at (3.65,3.05) {same\\set $S$};

  \draw[bigarrow] (4.15,3.05) -- (4.80,3.05);

  \node[note] at (5.85,4.75) {$Q_{d+1}=Q_d\times Q_1$};
  \begin{scope}[shift={(4.85,1.55)}]
    \GluedCube
  \end{scope}
\end{scope}

\end{tikzpicture}%
}
\caption{%
(a) Weighted square packing of typical size $|\mathcal B|\approx\alpha n$, with weight proportional to $(c/D)^{|\mathcal B|}$. 
(b) Residual graph $H=Q_d-V(\mathcal B)$ after removing the packing; most degrees are close to $pd$, with only few exceptional vertices. 
(c) Matching completion produces many edge-square almost-partitions with few singletons, counted via the permanent bound. 
(d) Layer gluing identifies layers with the same singleton set $S$. Singletons group into edges, yielding a partition counted by $R_{d+1}$. 
Together, square packings, matching completion, and layer gluing give the lower bound for $R_d$.}
\label{fig:lower-bound}
\end{figure}
\subsection{Uncovered probabilities for square packings}
Write $D=\binom d2$, the number of squares containing any fixed vertex of $Q_d$. For $0\le t\le c$, where
$
c=\frac{1-p}{p^4}=\frac{2+\sqrt3}{4},
$
define the \emph{partition function}
\[
I_d(t)=\sum_B\left(\frac tD\right)^{|B|},
\]
where the sum ranges over all collections $B$ of pairwise vertex-disjoint squares of $Q_d$.

Normalizing these weights defines a probability measure
$\Prob_t(B)=(t/D)^{|B|}/I_d(t)$ on square packings,
concentrated on the empty packing when $t=0$. For $U\subseteq V(Q_d)$, let $I_{d,U}(t)$ be the total weight of square packings that cover no vertex of $U$. For $v\in V(Q_d)\setminus U$, define the
\emph{conditional vacancy probability}
\[
P_{t,U}(v)=\frac{I_{d,U\cup\{v\}}(t)}{I_{d,U}(t)}.
\]
Thus $P_{t,U}(v)$ is the probability that $v$ is uncovered,
conditional on every vertex of $U$ being uncovered.

\begin{lemma}\label{lem:recursion}
For every square $F$ containing $v$, order $F \setminus \{v\}$ as $w_1, w_2, w_3$, and set $W_0 = \varnothing$, $W_1 = \{w_1\}$, $W_2 = \{w_1, w_2\}$.
Then
\begin{equation}\label{eq:recursion}
P_{t,U}(v)^{-1} = 1 + \frac{t}{D}\sum_{\substack{F\ni v\\F\cap U=\varnothing}}\prod_{j=1}^3 P_{t,U\cup\{v\}\cup W_{j-1}}(w_j).
\end{equation}
\end{lemma}
\begin{proof}
It is easy to show that
\[
I_{d,U}(t) = I_{d,U\cup\{v\}}(t) + \frac{t}{D}\sum_{\substack{v \in F \\F\cap U=\varnothing}} I_{d,U\cup F}(t).
\]
For a square $F=\{v,w_1,w_2,w_3\}$ in the sum, we have
\[
\begin{aligned}
\frac{I_{d,U\cup F}(t)}{I_{d,U\cup\{v\}}(t)}
=\frac{I_{d,U\cup\{v,w_1\}}(t)}{I_{d,U\cup\{v\}}(t)}
  \frac{I_{d,U\cup\{v,w_1,w_2\}}(t)}{I_{d,U\cup\{v,w_1\}}(t)}
  \frac{I_{d,U\cup F}(t)}{I_{d,U\cup\{v,w_1,w_2\}}(t)}
=\prod_{j=1}^{3}P_{t,U\cup\{v\}\cup W_{j-1}}(w_j).
\end{aligned}
\]
Dividing the preceding expression for $I_{d,U}(t)$ by $I_{d,U\cup\{v\}}(t)$ and using $P_{t,U}(v)=I_{d,U\cup\{v\}}(t)/I_{d,U}(t)$ proves \eqref{eq:recursion}.
\end{proof}

The recursion in Lemma~\ref{lem:recursion} suggests a limiting value for the conditional vacancy probabilities. Indeed, when $|U|$ is bounded, the number of squares containing $v$ and avoiding $U$ is $D-O(d)$. If the conditional vacancy probabilities in \eqref{eq:recursion} are approximated by a common value $x$, then
\[
x^{-1}\approx 1+\frac{t}{D}\cdot D x^3
=1+tx^3.
\]
This motivates the fixed-point equation $x+tx^4=1$. For each $t\in[0,c]$, the function $x\mapsto x+tx^4$ is strictly increasing on $[0,1]$, with values $0$ and $1+t$ at the endpoints. Hence there is a unique $p(t)\in(0,1]$ satisfying
\[
p(t)+tp(t)^4=1.
\]
In particular, $p(0)=1$, and $c=(1-p)/p^4$ implies $p(c)=p$. 

\begin{lemma}\label{lem:vacancy}
Uniformly for all $t \in [0, c]$, all sets $U$ with $|U| \le 3$, and all vertices $v \notin U$, we have 
\begin{equation}\label{eq:ptu}
P_{t,U}(v) = p(t) + O(\log d/d).
\end{equation}
Thus for every subset $S \subseteq V(Q_d)$ with $1 \le |S| \le 4$,
\begin{equation}\label{eq:jointvacancy}
\Prob_t(\text{all vertices in } S \text{ are uncovered}) = p(t)^{|S|} + O(\log d/d).
\end{equation}
\end{lemma}

\begin{proof}
Fix $t \in [0,c]$ and let $\ell = \lceil 10\log d \rceil$ and $\delta_d = (3\ell+3)(d-1)/D$.
We may assume that $d$ is sufficiently large that $\delta_d < 1$.
Iterate the recursion in~\eqref{eq:recursion} to depth $\ell$.
At each step the deleted set increases by at most three vertices.
Every deleted set arising in this expansion therefore has size at most $3\ell+3$.
Consequently the current vertex belongs to between $(1-\delta_d)D$ and $D$ squares disjoint from the deleted set at each step of the recursion.

For $s \ge 0$ define $T_s(x) = (1+sx^3)^{-1}$.
Initialize $a_0 = 0$ and $b_0 = 1$.
For $i \ge 0$ define the recursive sequences
\[
a_{i+1} = T_t(b_i) \quad \text{and} \quad b_{i+1} = T_{t(1-\delta_d)}(a_i).
\]
We claim that $a_\ell \le P_{t,U}(v) \le b_\ell$.
Starting with the bounds $0 \le P_{t,W}(x) \le 1$ at the leaves we apply induction towards the root.
If each factor on the right hand side of~\eqref{eq:recursion} lies in $[a_i, b_i]$, then each product lies in $[a_i^3, b_i^3]$.
The bounds on the number of summands imply that the corresponding probability lies in $[a_{i+1}, b_{i+1}]$.
Because $T_t$ is decreasing and $T_t(p(t)) = p(t)$, induction also yields $a_i \le p(t) \le b_i$ for every $i$.

We next bound the difference $b_i - a_i$.
For $s \in [0,c]$ and $x \in [0,1]$ differentiation yields
\begin{equation}\label{eq:contraction}
|T_s'(x)| = \frac{3sx^2}{(1+sx^3)^2} \le \left(\frac{16c}{27}\right)^{1/3}.
\end{equation}
Let $\lambda$ denote this upper bound, which is strictly less than $1$.
We also have $0 \le T_{t(1-\delta_d)}(x) - T_t(x) \le c\delta_d$ throughout $[0,1]$.
The mean value theorem therefore implies that $b_{i+1} - a_{i+1} \le \lambda(b_i - a_i) + c\delta_d$.
Iterating this inequality yields $b_\ell - a_\ell \le \lambda^\ell + c\delta_d/(1-\lambda)$.
Because $\delta_d = O(\log d/d)$ and $\lambda^\ell = O(d^{-1})$, this difference is $O(\log d/d)$.
Since both $P_{t,U}(v)$ and $p(t)$ lie in $[a_\ell, b_\ell]$, the first assertion follows.

Finally write $S = \{v_1, \ldots, v_r\}$ with $r \le 4$.
By successive conditioning the probability that every vertex of $S$ is uncovered equals $\prod_{j=1}^r P_{t,\{v_1,\ldots,v_{j-1}\}}(v_j)$.
Each conditioning set has size at most three.
This guarantees that the first assertion applies to each factor, which establishes~\eqref{eq:jointvacancy}.
\end{proof}

\subsection{The partition function}

We determine the partition function by integrating its logarithmic derivative, following the standard occupancy fraction approach; see, for example,~\cite{DaviesJenssenPerkinsRoberts}.

\begin{lemma}\label{lem:freeenergy}
The independence polynomial satisfies
\begin{equation}\label{eq:freeenergy}
\log I_d(c) = nF + O\left(n\frac{\log d}{d}\right),
\end{equation}
where $F = -2\log p - \frac{3}{2}(1 - p).$
\end{lemma}

\begin{proof}
Differentiating the partition function and removing a
distinguished square gives
$I_d'(t)=D^{-1}\sum_C I_{d,C}(t)$,
where the sum ranges over all squares $C$ of $Q_d$.
There are $nD/2$ such squares. By Lemma~\ref{lem:vacancy},
\[
\frac{I_d'(t)}{nI_d(t)}
=\frac{1}{nD}\sum_C
\Prob_t(\text{all vertices of }C\text{ are uncovered})
=\frac12p(t)^4+O\left(\frac{\log d}{d}\right),
\]
uniformly for $t\in[0,c]$.
Since $I_d(0)=1$, integration yields
\begin{equation}\label{eq:freeintegral}
\frac1n\log I_d(c)
=\frac12\int_0^c p(t)^4\,dt
+O\left(\frac{\log d}{d}\right).
\end{equation}
With the substitution $z=p(t)$, we have
$t=(1-z)/z^4$, and hence
$\frac12\int_0^c p(t)^4\,dt
=\int_p^1(2/z-3/2)\,dz
=-2\log p-\frac32(1-p)=F$.
This proves~\eqref{eq:freeenergy}.
\end{proof}

\subsection{Matchings in the residual graph}

Throughout this subsection, square packings are sampled
according to $\Prob_c$. Let $\rho_d=(\log d/d)^{1/3}$. Lemma \ref{lem:goodpackings} shows that a random square packing typically has size close to $\alpha n$ and leaves a bipartite graph in which almost all vertices have degree close to $pd$.

Alon, Balogh, and Potapov~\cite[proof of Proposition~1.5]{ABP} obtained a lower bound by combining disjoint squares with matchings in the remaining graph. We refine this approach using the weighted square packing model to determine the sharp exponential constant.
\begin{lemma}\label{lem:goodpackings}
There exists an absolute constant $C_0>0$ such that, for all sufficiently large $d$, a square packing $B$ sampled according to $\Prob_c$ satisfies the following properties with probability at least $1/2$. Writing $H=Q_d-V(B)$, we have
\[
\bigl||B|-\alpha n\bigr|\le n\rho_d,
\]
and all but at most $C_0n\rho_d$ vertices $v\in V(H)$ satisfy
\[
|\deg_H(v)-pd|\le d\rho_d.
\]
\end{lemma}

\begin{proof}
For each $v\in V(Q_d)$, let $I_v$ be the indicator that $v$ is uncovered by $B$. By Lemma~\ref{lem:vacancy}, for distinct vertices $u,v,w$, we have
$
\E I_v=p+O(\log d/d)$,
$\E I_uI_v=p^2+O(\log d/d)$ and
$\E I_uI_vI_w=p^3+O(\log d/d).
$
Since $4|B|=2n-\sum_v I_v$ and $\alpha=(1-p)/2$, we have
$
\E|B|=\alpha n+O(n\log d/d)$ and
$\Var(|B|)=O(n+n^2\log d/d).
$
By Chebyshev's inequality,
\[
\begin{aligned}
\Prob_c\bigl(\bigl||B|-\alpha n\bigr|>n\rho_d\bigr)
&\le \frac{4\Var(|B|)}{n^2\rho_d^2}
=O\left(\frac{1}{n\rho_d^2}
+\frac{\log d}{d\rho_d^2}\right)
=O(\rho_d)<\frac{1}{4}.
\end{aligned}
\]

Next, fix $v\in V(Q_d)$ and let $Y_v=\sum_{u\sim v}I_u$. Conditional on $I_v=1$, $d_{Q_d-V(B)}(v)=Y_v$. Thus,
\[
\begin{aligned}
\E(Y_v\mid I_v=1)
&=\sum_{u\sim v}\frac{\E I_uI_v}{\E I_v}
=pd+O(\log d),\\
\E(Y_v^2\mid I_v=1)
&=\sum_{u\sim v}\frac{\E I_uI_v}{\E I_v}
+\sum_{\substack{u,w\sim v\\u\ne w}}
\frac{\E I_uI_vI_w}{\E I_v}=dp+d(d-1)p^2+O(d\log d).
\end{aligned}
\]
Hence,
$
\Var(Y_v\mid I_v=1)=O(d\log d).
$
Since $\log d=o(d\rho_d)$, by Chebyshev's inequality,
\[
\begin{aligned}
&\Prob_c\bigl(|Y_v-pd|>d\rho_d\mid I_v=1\bigr)=O\left(\frac{\log d}{d\rho_d^2}\right)
=O(\rho_d).
\end{aligned}
\]

Let 
$N_{\mathrm{bad}}
=\sum_{v\in V(Q_d)}
I_v\,\mathbf1_{\{|Y_v-pd|>d\rho_d\}}$. Then
$\E N_{\mathrm{bad}}
=\sum_{v\in V(Q_d)}
\Prob_c\bigl(I_v=1,\ |Y_v-pd|>d\rho_d\bigr)=O(n\rho_d).$
Choosing $C_0$ sufficiently large, by Markov's inequality,
\[
\Prob_c(N_{\mathrm{bad}}>C_0n\rho_d)
\le\frac{\E N_{\mathrm{bad}}}{C_0n\rho_d}
\le\frac14.
\]
Hence both conditions hold simultaneously with probability at least $1/2$.
\end{proof}

We now combine the square packings from Lemma~\ref{lem:goodpackings} with matchings in their residual graphs to construct a large family of subcube partitions with few singleton parts.

\begin{proposition}\label{prop:almostcomplete}
There exist absolute constants $C_1,C_2>0$ such that, for all sufficiently large $d$, there is a family
$\mathcal A_d\subseteq\mathcal P_{\{0,1,2\}}(d)$ in which every partition has at most $C_1n\rho_d$ singleton vertices of each parity and
\begin{equation}\label{eq:almostcomplete}
\log|\mathcal A_d|
\ge n(\log d-1+\gamma)-C_2n\rho_d\log d.
\end{equation}
\end{proposition}

\begin{proof}
Let $\mathcal G_d$ be the family of square packings satisfying the two conditions in Lemma~\ref{lem:goodpackings}. Since $\Prob_c(\mathcal G_d)\ge1/2$, we have
$
\sum_{B\in\mathcal G_d}
\left(\frac cD\right)^{|B|}
\ge\frac12 I_d(c).
$
Every $B\in\mathcal G_d$ satisfies $|B|\ge\alpha n-n\rho_d$. Since $\displaystyle \f{c}{D}<1$ for sufficiently large $d$,
$
|\mathcal G_d|
\ge\frac12 I_d(c)
\left(\frac Dc\right)^{\alpha n-n\rho_d}.
$
By Lemma~\ref{lem:freeenergy},
\begin{equation}\label{eq:goodcount}
\log|\mathcal G_d|
\ge nF+\alpha n\log(D/c)
-O(n\rho_d\log d).
\end{equation}

Fix $B\in\mathcal G_d$ and let $H=Q_d-V(B)$. Since every square contains two vertices of each parity, $H$ has
$
b=n-2|B|=pn+O(n\rho_d)
$
vertices in each part. Moreover, all but at most $C_0n\rho_d$ vertices of $H$ have degree in the interval $[pd-d\rho_d,pd+d\rho_d]$.

Let $q_d=\lceil pd+2d\rho_d\rceil$. By Lemma~\ref{lem:goodpackings}, all but at most $C_0n\rho_d$ vertices of $H$ have degree at most $pd+d\rho_d<q_d$. We delete edges incident with the remaining vertices until every vertex has degree at most $q_d$, obtaining a subgraph $H'\subseteq H$. Since $\Delta(H)\le d$, at most $C_0nd\rho_d$ edges are deleted.

Set $L=bq_d-|E(H')|$. Summing the degrees over the even vertices of $H$, we obtain
$
0\le L
=\sum_{\substack{v\in V(H)\\v\text{ even}}}
(q_d-\deg_H(v))
+|E(H)\setminus E(H')|\le b(3d\rho_d+1)
+C_0n\rho_d q_d+C_0nd\rho_d=O(nd\rho_d).
$

Since $q_d=pd+O(d\rho_d)=\Theta(d)$ and $L=O(nd\rho_d)$, we may set
$a=\lceil L/q_d\rceil=O(n\rho_d)$.
By Lemma~\ref{lem:completion}, the graph $H'$ has at least
$
\left(\frac{q_d}{e}\right)^b
\exp\left(-\left\lceil\frac{L}{q_d}\right\rceil(1+\log q_d)\right)
\ge
\exp
(b(\log(pd)-1)-O(n\rho_d\log d))
$
matchings leaving at most $a$ vertices uncovered in each part.

Each such matching, together with the squares of $B$ and the uncovered vertices as singleton parts, determines a partition in $\mathcal P_{\{0,1,2\}}(d)$. Hence there is a family $\mathcal A_d$ in which every partition has at most $C_1n\rho_d$ singleton vertices of each parity and
$
\log|\mathcal A_d|
\ge\log|\mathcal G_d|
+pn(\log(pd)-1)-O(n\rho_d\log d)\ge nF+\alpha n\log(D/c)
+pn(\log(pd)-1)-O(n\rho_d\log d).
$
Recall that $D=\binom d2$ and $2\alpha+p=1$ and $2c=p^{-2}$.
Combining these with $F=-2\log p-\frac32(1-p)$ simplifies the constant terms to
$
F-\alpha\log(2c)+p\log p-p
=-\log p-\alpha-1=\gamma-1.
$
Substituting this back gives
$
\log|\mathcal A_d|
\ge n(\log d-1+\gamma)
-O(n\rho_d\log d),
$
as required.
\end{proof}

\subsection{The lower bound for $R_d$}

We now use the product construction in Lemma~\ref{lem:layers} to obtain partitions without singleton parts.

\begin{proof}[Proof of the lower bound for $R_d$ in Theorem~\ref{thm:main}]
Let $\mathcal A=\mathcal A_{d-1}$ be the family from Proposition~\ref{prop:almostcomplete}. Each parity class of $Q_{d-1}$ has $n/2$ vertices. Since every edge and square contains equally many vertices of each parity, each partition in $\mathcal A$ has the same number of even and odd singleton vertices.

Let $K$ be the number of distinct singleton sets among the partitions in $\mathcal A$. By Proposition~\ref{prop:almostcomplete}, each such set contains at most $C_1n\rho_{(d-1)}/2$ vertices of each parity. Hence
$
K\le
\sum_{0\le t\le C_1n\rho_{(d-1)}/2}
\binom{n/2}{t}^{2}
\le \exp\bigl(O(n\rho_{(d-1)}\log d)\bigr).
$

By Lemma~\ref{lem:layers}, with $r=1$ and $\mathcal D=\{1,2\}$,
$
\displaystyle R_d\ge\frac{|\mathcal A|^2}{K}.
$
Together with Proposition~\ref{prop:almostcomplete}, this yields
$
\log R_d
\ge 2\log|\mathcal A|-\log K \ge n(\log(d-1)-1+\gamma)
-O(n\rho_{(d-1)}\log d).
$
Since $\log(d-1)=\log d+O(1/d)$ and
$
\rho_{(d-1)}\log d
=O\bigl(d^{-1/3}(\log d)^{4/3}\bigr),
$
the result follows.
\end{proof}

\section{Higher-dimensional subcubes}
\label{sec:highdim}

In this section, we show that allowing subcubes of dimension at least three increases the number of partitions by at most a factor of $\exp(o(n))$. The proof combines the coordinate encoding of Alon, Balogh, and Potapov~\cite[proof of Proposition~1.8]{ABP} with the uniform upper bound for partitions into singletons, edges, and squares on arbitrary vertex subsets established in Section~\ref{sec:upper}.

For $0\le T\le n$, let $f(d;T)$ count partitions in which the parts of dimension at least three cover $T$ even and $T$ odd vertices. Thus $f(d)=\sum_T f(d;T)$ and $f(d;0)=Z_d$.
\begin{lemma}\label{lem:highdimcount}
Uniformly for $0\le T\le n$,
\begin{equation}\label{eq:highdimcount}
f(d;T)\le\exp\bigl(n(\log d-1+\gamma)+O(nd^{-1/3})\bigr)\binom nT\bigl(2e^{1-\gamma}d^{-1/4}\bigr)^T.
\end{equation}
\end{lemma}

\begin{proof}
Consider a partition counted by $f(d;T)$, and let $A_e$ be the set of even vertices covered by its parts of dimension at least three. Since $|A_e|=T$, there are $\binom nT$ choices for $A_e$.

Fix $A_e$. We use the coordinate encoding of Alon, Balogh, and Potapov~\cite[proof of Proposition~1.8]{ABP}. For each part $C$ of dimension $k\ge3$, let $u_C$ be its lexicographically smallest odd vertex. At each even vertex $v\in C$, record the coordinate $j$ if $v=u_C\oplus e_j$, and record $0$ otherwise, where $e_j$ is the $j$th unit vector. Exactly $k$ of the $2^{k-1}$ even vertices of $C$ receive nonzero records. Since $k/2^{k-1}\le3/4$ for $k\ge3$, at most $3T/4$ records are nonzero.

These records uniquely determine all parts of dimension at least three. Indeed, each nonzero record $(v,j)$ identifies $u_C=v\oplus e_j$, 
where $e_j$ is the $j$th unit vector and $\oplus$ denotes coordinatewise addition modulo $2$. The coordinate labels corresponding to the same $u_C$ give precisely the free coordinates of $C$. Thus, for a fixed $A_e$, the number of possible collections of such parts is at most
\[
\sum_{j=0}^{\lfloor3T/4\rfloor}\binom Tj d^j
\le 2^Td^{3T/4}.
\]

Each part of positive dimension contains equally many vertices of each parity. Hence, after removing all parts of dimension at least three, exactly $2(n-T)$ vertices remain, and their parts have dimensions at most two. By Proposition~\ref{prop:subsets}, these remaining vertices admit at most
$\exp((n-T)(\log d-1+\gamma)+O(nd^{-1/3}))$
partitions. Consequently,
\[
\begin{aligned}
f(d;T)
&\le \binom nT 2^Td^{3T/4}
\exp\left((n-T)(\log d-1+\gamma)
+O(nd^{-1/3})\right)\\
&=\exp\left(n(\log d-1+\gamma)
+O(nd^{-1/3})\right)
\binom nT\left(2e^{1-\gamma}d^{-1/4}\right)^T,
\end{aligned}
\]
as required.
\end{proof}

We now prove Theorem~\ref{thm:main}.

\begin{proof}[Proof of Theorem~\ref{thm:main}]
By Lemma~\ref{lem:highdimcount} and the binomial theorem,
\begin{equation}\label{eq:fullupper}
\begin{aligned}
f(d)
&=\sum_{T=0}^n f(d;T)\le \exp\left(n(\log d-1+\gamma)+O(nd^{-1/3})\right)
\left(1+2e^{1-\gamma}d^{-1/4}\right)^n.
\end{aligned}
\end{equation}
Since $\log(1+x)\le x$ for $x\ge0$, we obtain
$\log f(d)\le n(\log d-1+\gamma)+O(nd^{-1/4})$.
On the other hand, the lower bound established in Section~\ref{sec:lower} gives
$
\log R_d\ge n(\log d-1+\gamma)
-O\left(nd^{-1/3}(\log d)^{4/3}\right).
$
Moreover, taking $A=V(Q_d)$ in Proposition~\ref{prop:subsets} yields
$
\log Z_d\le n(\log d-1+\gamma)+O(nd^{-1/3}).
$
Together with $R_d\le Z_d\le f(d)$, these estimates prove Theorem~\ref{thm:main}.
\end{proof}


\section{The structure of a typical partition}\label{sec:typical}

In this section, we prove Theorem~\ref{thm:typical}, which describes the typical structure of a uniformly random subcube partition. We show that the numbers of squares and edges concentrate around $\alpha n$ and $pn$, respectively, while singleton vertices and vertices covered by subcubes of dimension at least three form a vanishing proportion of $V(Q_d)$. The proof combines the counting estimates from Section~\ref{sec:upper} with a bound on the contribution of higher-dimensional subcubes, see Lemma \ref{lem:highdimtail}.

\begin{lemma}\label{lem:highdimtail}
There is an absolute constant $K > 0$ such that, for $T_0 = \lceil Knd^{-1/4}\rceil$,
\begin{equation}\label{eq:highdimtail}
\frac{1}{f(d)}\sum_{T\ge T_0}f(d;T)\le\exp\bigl(-\Omega(nd^{-1/4})\bigr).
\end{equation}
\end{lemma}
\begin{proof}
Choose $K > 4e^{2-\gamma}$.
Using the bound $\binom{n}{T} \le (en/T)^T$, every $T \ge T_0$ satisfies
\[
\binom{n}{T} (2e^{1-\gamma}d^{-1/4})^T \le 2^{-T}.
\]
Summing~\eqref{eq:highdimcount} over all $T \ge T_0$ and dividing by the lower bound on $R_d \le f(d)$ gives~\eqref{eq:highdimtail}, as both $nd^{-1/3}$ and $nd^{-1/3}(\log d)^{4/3}$ are $o(nd^{-1/4})$.
\end{proof}
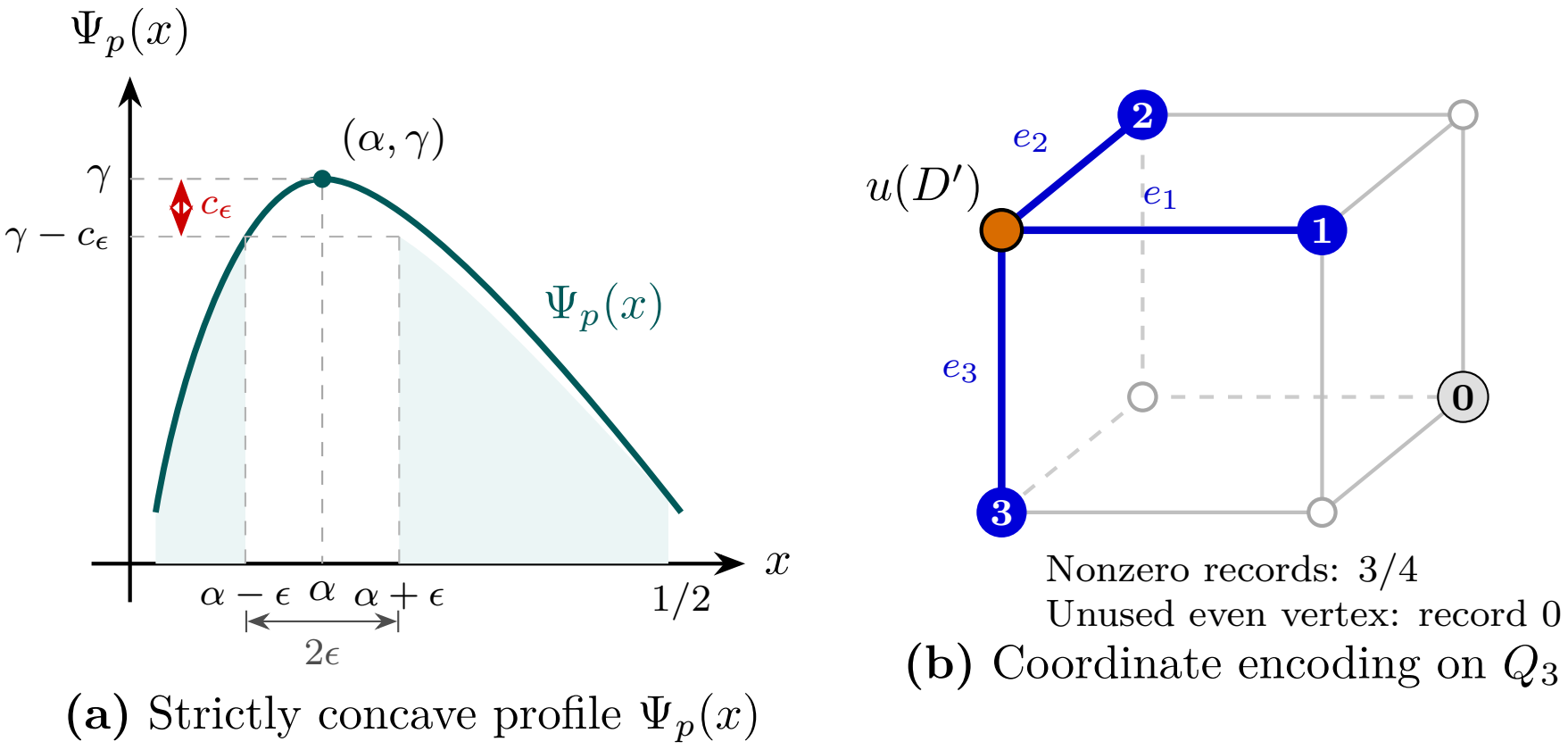
\begin{figure}[htbp]
\centering
\begin{tikzpicture}[>=Stealth, scale=0.95]

\begin{scope}[shift={(0, 0)}]
    \draw[->, thick] (-0.3, 0) -- (4.8, 0) node[right, font=\small] {$x$};
    \draw[->, thick] (0, -0.3) -- (0, 3.8) node[above, font=\small] {$\Psi_p(x)$};

    \coordinate (Peak) at (1.5, 3.0);
    \coordinate (LeftBand) at (0.9, 2.55);
    \coordinate (RightBand) at (2.1, 2.55);

    \fill[teal!8] (0.2, 0) -- (0.9, 0) -- (LeftBand) .. controls (0.5, 1.8) and (0.3, 1.0) .. (0.2, 0.4) -- cycle;
    \fill[teal!8] (2.1, 0) -- (4.2, 0) -- (4.2, 0.5) .. controls (3.2, 1.6) and (2.5, 2.3) .. (RightBand) -- cycle;

    \draw[line width=1.3pt, teal!70!black] 
        (0.2, 0.4) .. controls (0.4, 1.6) and (0.9, 3.0) .. (Peak)
        .. controls (2.1, 3.0) and (3.2, 1.8) .. (4.3, 0.4);

    \draw[dashed, gray!70] (0, 3.0) node[left, font=\footnotesize, text=black] {$\gamma$} -- (Peak) -- (1.5, 0) node[below, font=\footnotesize, text=black] {$\alpha$};
    \fill[teal!70!black] (Peak) circle (2pt) node[above right, font=\footnotesize, text=black] {$(\alpha, \gamma)$};

    \draw[dashed, gray!60] (0.9, 0) node[below, font=\scriptsize, text=black] {$\alpha-\epsilon$} -- (LeftBand);
    \draw[dashed, gray!60] (2.1, 0) node[below, font=\scriptsize, text=black] {$\alpha+\epsilon$} -- (RightBand);
    \draw[dashed, gray!60] (0, 2.55) node[left, font=\scriptsize, text=black] {$\gamma-c_\epsilon$} -- (RightBand);

    \draw[<->, thick, red!80!black] (0.4, 2.55) -- (0.4, 3.0) node[midway, right, font=\scriptsize] {$c_\epsilon$};
    \draw[|<->|, thin, black!70] (0.9, -0.45) -- (2.1, -0.45) node[midway, below, font=\scriptsize] {$2\epsilon$};

    \node[below, font=\scriptsize] at (4.3, 0) {$1/2$};
    \node[teal!70!black, font=\small] at (3.7, 2.0) {$\Psi_p(x)$};
    \node at (2.2, -1.2) [font=\small] {\textbf{(a)} Strictly concave profile $\Psi_p(x)$};
\end{scope}

\begin{scope}[shift={(6.8, 0.4)}]
    \coordinate (O)   at (0, 0);
    \coordinate (V1)  at (2.5, 0);
    \coordinate (V2)  at (1.1, 0.9);
    \coordinate (V12) at (3.6, 0.9);
    \coordinate (V3)  at (0, 2.2);
    \coordinate (V13) at (2.5, 2.2);
    \coordinate (V23) at (1.1, 3.1);
    \coordinate (V123)at (3.6, 3.1);

    \draw[thick, dashed, gray!40] (O) -- (V2);
    \draw[thick, dashed, gray!40] (V2) -- (V12);
    \draw[thick, dashed, gray!40] (V2) -- (V23);

    \draw[thick, gray!50] (O) -- (V1);
    \draw[thick, gray!50] (V1) -- (V12);
    \draw[thick, gray!50] (V1) -- (V13);
    \draw[thick, gray!50] (V12) -- (V123);
    \draw[thick, gray!50] (V23) -- (V123);
    \draw[thick, gray!50] (V13) -- (V123);

    \draw[line width=1.6pt, blue!80!black] (V3) -- (V13) node[midway, above, font=\scriptsize] {$e_1$};
    \draw[line width=1.6pt, blue!80!black] (V3) -- (V23) node[midway, above left, font=\scriptsize] {$e_2$};
    \draw[line width=1.6pt, blue!80!black] (V3) -- (O)   node[midway, left, font=\scriptsize] {$e_3$};

    \foreach \pt in {V1, V2, V123} {
        \fill[white] (\pt) circle (3pt);
        \draw[gray!70, thick] (\pt) circle (3pt);
    }

    \fill[orange!85!black, draw=black, thick] (V3) circle (4.5pt);
    \node[above left, font=\small, text=black] at (V3) {$u(D')$};

    \node[circle, fill=blue!85!black, text=white, inner sep=1.2pt, font=\scriptsize\bfseries] at (V13) {1};
    \node[circle, fill=blue!85!black, text=white, inner sep=1.2pt, font=\scriptsize\bfseries] at (V23) {2};
    \node[circle, fill=blue!85!black, text=white, inner sep=1.2pt, font=\scriptsize\bfseries] at (O)   {3};
    \node[circle, fill=gray!25, draw=black, text=black, inner sep=1.2pt, font=\scriptsize\bfseries] at (V12) {0};

    \node[anchor=west, font=\scriptsize, align=left] at (0.2, -0.6) {
        Nonzero records: $3/4$\\
        Unused even vertex: record $0$
    };

    \node at (1.8, -1.2) [font=\small] {\textbf{(b)} Coordinate encoding on $Q_3$};
\end{scope}

\end{tikzpicture}
\caption{Geometric intuition for Theorem~\ref{thm:typical}.
(a) A schematic illustration of the strictly concave function
$\Psi_p(x)$, maximized at $\alpha$.
(b) Coordinate encoding on a three-dimensional subcube.}
\label{fig:intuition}
\end{figure}
Now we prove Theorem~\ref{thm:typical}.
\begin{proof}[Proof of Theorem~\ref{thm:typical}]
Fix $\varepsilon > 0$.
For a uniformly random partition into edges and squares, sum~\eqref{eq:densitybound} with $A = V(Q_d)$ over all values satisfying $|s - \alpha n| \ge \varepsilon n$.
By the lower bound in Theorem~\ref{thm:main},
\begin{equation}\label{eq:Rconcentration}
\Prob\bigl(|S_d - \alpha n| \ge \varepsilon n\bigr) \le \exp\bigl(-\Omega_\varepsilon(n)\bigr).
\end{equation}
Singletons and higher dimensional parts are completely absent in this family.

Next consider the family $\calP_{\{0,1,2\}}(d)$ counted by $Z_d$.
Let $t$ be the number of singleton vertices of each parity.
By Lemma~\ref{lem:direction}, $Z_{d,t} \le \binom{n}{t} d^{n-t}$.
For $x = (t/n) \ge (2/\log d)$, the function $h(x) - x\log d$ is strictly decreasing for large $d$, and its value at $(2/\log d)$ is $(-2 + o(1))$.
Thus, using the lower bound from Theorem~\ref{thm:main},
\begin{equation}\label{eq:Zsingletail}
\frac{1}{Z_d}\sum_{t \ge 2n/\log d} Z_{d,t} \le e^{-n/2}
\end{equation}
for all sufficiently large $d$.

For $t < (2n/\log d)$, the set remaining after deleting the singletons is balanced with $b = n - t$ vertices of each parity.
If $|s - \alpha n| \ge \varepsilon n$, then $|s - \alpha b| \ge \varepsilon n/2$ for large $d$.
By~\eqref{eq:densitybound}, each such residual set has at most $\exp(n(\log d - 1 + \gamma) - \varepsilon^2 n/4 + o(n))$ partitions with any one such $s$.
This error is uniform in the set, $t$, and $s$.
The number of possible singleton sets in this range is bounded by
\[
\sum_{t < 2n/\log d}\binom{n}{t}^2 = \exp\left(O\left(n\frac{\log\log d}{\log d}\right)\right) = \exp(o(n)).
\]
There are at most $n + 1$ possible values for $s$.
Together with~\eqref{eq:Zsingletail} and the lower bound on $Z_d$, this proves that for some strictly positive constant $\eta = \eta(\varepsilon) > 0$, the number of partitions counted by $Z_d$ with $|S_d - \alpha n| \ge \varepsilon n$ is at most $Z_d e^{-\eta n}$.
Equation~\eqref{eq:Zsingletail} also implies that $U_d/n \to 0$ in probability in this family.

Finally, consider unrestricted partitions in $\calP(d)$.
By Lemma~\ref{lem:highdimtail}, we may lose an exceptional set of probability tending to zero and assume that $T = W_d/2 < T_0$.
Replacing each higher dimensional part by its constituent singleton vertices defines a map to $\calP_{\{0,1,2\}}(d)$ that preserves the number of squares and cannot decrease the number of singletons.
For every image partition, the number of preimages with $T < T_0$ satisfies
\begin{equation}\label{eq:fibers}
\sum_{0 \le T < T_0}\binom{n}{T} 2^T d^{3T/4} = \exp\bigl(O(nd^{-1/4}\log d)\bigr) = \exp(o(n)),
\end{equation}
owing to the encoding established in Lemma~\ref{lem:highdimcount}.
The exponentially small exceptional sets just established for $Z_d$ therefore produce only $o(f(d))$ preimages, because $f(d) \ge Z_d$.
This establishes square concentration and the limit $U_d/n \to 0$ in probability for unrestricted partitions.
The bound $W_d/n \to 0$ in probability follows directly from~\eqref{eq:highdimtail}.

In all three partition families, the global vertex conservation identity
\[
2E_d + 4S_d + U_d + W_d = 2n
\]
now ensures that $E_d/n \to 1 - 2\alpha = p$ in probability, which completes the proof.
\end{proof}

\section{Partitions into subcubes of a fixed dimension}
\label{sec:fixedr}

We prove Theorem~\ref{thm:fixedr} by combining the estimate of Alon, Balogh, and Potapov~\cite[Proposition~1.7]{ABP} with Lemma~\ref{lem:layers}. The latter allows us to eliminate singleton parts while preserving the leading term in the logarithm of the count.

\begin{proof}[Proof of Theorem~\ref{thm:fixedr}]
Fix an integer $r\ge2$. By Alon, Balogh, and Potapov~\cite[Proposition~1.7]{ABP}, we have $\log f_{0,r}(d)=(r/2^{r-1}+o(1))n\log d$. Since $f_r(d)\le f_{0,r}(d)$, this proves the required upper bound.

For the lower bound, let $k=d-r$ and apply Lemma~\ref{lem:layers} with $\mathcal A=\calP_{\{0,r\}}(k)$ and $\mathcal D=\{r\}$. Since $Q_k$ has $2^k$ vertices, there are at most $2^{2^k}$ possible singleton sets. Hence
\begin{equation}\label{eq:fixedrlayers}
f_r(d)\ge
\frac{f_{0,r}(k)^{2^r}}
     {2^{(2^r-1)2^k}}.
\end{equation}
The same result of Alon, Balogh, and Potapov implies that $\log f_{0,r}(k)=(r/2^{r-1}+o(1))2^{k-1}\log k$. Taking logarithms in~\eqref{eq:fixedrlayers}, and noting that $2^r2^{k-1}=n$ and $\log k\sim\log d$, we obtain $\log f_r(d)\ge(r/2^{r-1}+o(1))n\log d$, as required.
\end{proof}

For $r=2$, the construction uses four parallel copies of $Q_k$. In each layer, we choose a partition with the same singleton set $S$, and for every $v\in S$ the corresponding singletons form the square $\{v\}\times Q_2$. The partitions in different layers need not coincide. Requiring their singleton sets to agree incurs a loss of only $O(2^k)$ in the logarithm of the count, which is negligible compared with $2^k\log k$.

A more precise upper bound follows from Lemma~\ref{lem:entropy}. Let $\mathcal H$ be the hypergraph on $V(Q_d)$ whose edges are the vertex sets of the $r$-dimensional subcubes. Its perfect matchings correspond to the partitions counted by $f_r(d)$. This hypergraph is $2^r$-uniform and $\binom dr$-regular. Two vertices at Hamming distance $j\le r$ belong to $\binom{d-j}{r-j}$ common edges, so its maximum codegree is $\binom{d-1}{r-1}$. Since $\binom{d-1}{r-1}/\binom dr=r/d$, Lemma~\ref{lem:entropy} yields
\begin{equation}\label{eq:pureupper}
\log f_r(d)
\le \frac{2^d}{2^r}
\left(\log\binom dr-(2^r-1)\right)
+O_r\left(2^d d^{-1/(2^r-1)}\right).
\end{equation}
In particular, for $r=2$ we obtain
\begin{equation}\label{eq:puresquareconstant}
\log f_2(d)
\le n\log d-\frac{3+\log2}{2}n+O(nd^{-1/3}).
\end{equation}
The lower-bound argument above determines the term of order $n\log d$, but does not determine the coefficient of $n$ for pure square tilings.
\section{Concluding remarks}
\label{sec:concluding}

Our results determine the second-order asymptotics of $f(d)$ and $f_{\le2}(d)$, identify the typical structure of a uniformly random subcube partition, and establish the leading asymptotics for fixed-dimensional and $q$-ary partitions. Several  questions remain open.

Theorem~\ref{thm:fixedr} determines the leading term of $\log f_r(d)$ for every fixed $r\ge2$, but leaves the next-order term open. 
\begin{problem}
Determine whether, for each fixed $r\ge2$, there exists a constant $c_r$ such that
\[
\log f_r(d)=\frac{r}{2^{r-1}}n\log d+c_r n+o(n).
\]
\end{problem}
Even for pure square tilings ($r=2$), deciding whether $c_2=-(3+\log 2)/2$ as suggested by~\eqref{eq:puresquareconstant} remains open.

Corollary~\ref{cor:ratios} gives $\log(Z_d/R_d)=O(nd^{-1/3}(\log d)^{4/3})$. On the other hand, Alon, Balogh, and Potapov~\cite{ABP} proved that $\log(m'(d)/m(d))=\Theta(n/\sqrt d)$. This motivates the following problem.

\begin{problem}
Is $\log(Z_d/R_d)=\Theta(n/\sqrt d)$ as $d\to\infty$?
\end{problem}



Finally, Corollary~\ref{cor:alphabet} gives the leading asymptotics for partitions of $[q]^d$ under fixed dimension restrictions. For every $q\ge3$, the function $r/q^r$ attains its maximum uniquely at $r=1$. It remains open to determine the second-order asymptotics and to decide whether $f^{(q)}(d)/f^{(q)}_{\{1\}}(d)=\exp(o(q^d))$, where $f^{(q)}(d)$ counts unrestricted partitions of $[q]^d$.

\section*{Declaration of generative AI}
During the preparation and revision of this manuscript, OpenAI's ChatGPT was consulted to gain insights from small examples, bridge intermediate arguments, and tedious calculation. Specifically, this assistance helped the authors detect an oversight in the parity-reduction step of Proposition~\ref{prop:weighted}, establish the uniform contraction estimate for the nonlinear operator in Lemma~\ref{lem:vacancy}, and track the quantitative error dependence on the codegree parameter in Lemma~\ref{lem:entropy}. In addition, ChatGPT was used to help write Python scripts for finite computational checks, suggest stylistic refinements to improve readability, and assist with preliminary reference checking. The authors reviewed
and verified the mathematical arguments and references and take full responsibility for the final content.

\appendix
\renewcommand{\thetheorem}{\Alph{section}.\arabic{theorem}}
\section{An entropy bound for labeled hypergraph matchings}\label{app:entropy}

We provide a quantitative version of Luria's entropy argument~\cite[Theorem~3.1]{Luria}, allowing for nonregular hypergraphs and distinguishable parallel edges. Related entropy methods appear in~\cite{LinialLuria,Radhakrishnan}.

\begin{lemma}\label{lem:entropy}
Fix an integer $r \ge 3$. Let $\mathcal{H}$ be an $r$-uniform multihypergraph on $N$ vertices, with distinguishable parallel edges, maximum degree at most $K$, and maximum codegree $\Delta_2$, both counted with multiplicities. If the ratio satisfies
\[
\delta = \frac{1 + \binom{r}{2}\Delta_2}{K} \le \frac{1}{2},
\]
then its number $M(\mathcal{H})$ of labeled perfect matchings satisfies
\begin{equation}\label{eq:luriabound}
M(\mathcal{H}) \le \left(\frac{K}{e^{r-1}}\right)^{N/r} \exp\bigl(O_r(N\delta^{1/(r-1)})\bigr).
\end{equation}
\end{lemma}

\begin{proof}
When $M(\mathcal{H}) = 0$, the inequality holds trivially.
Otherwise, let $X$ be a uniformly chosen labeled perfect matching, and let $X_v$ denote its edge containing vertex $v$.
Independently assign each vertex a uniform priority $U_v \in [0, 1]$, and expose the random variables $X_v$ in decreasing order of priority.
With probability one, all vertex priorities are distinct.

For fixed priorities, let $\mathcal{F}_v$ represent the previously exposed information. Whether $v$ is already covered by a revealed matching edge is completely determined by $\mathcal{F}_v$.
If vertex $v$ is already covered, the conditional entropy of $X_v$ vanishes.
Otherwise, let $\mathcal{N}_v$ count the labeled edges through $v$ that are disjoint from all previously revealed matching edges.
These candidates contain all possible values of $X_v$.
Writing $A_v$ for the event that $v$ remains uncovered, the chain rule combined with the logarithmic bound on the support size yields
\begin{equation}\label{eq:entropy_chain}
H(X) \le \sum_v \E_{X, U}\bigl[\mathbf{1}_{A_v} \log \mathcal{N}_v\bigr].
\end{equation}
The event $A_v$ occurs precisely when $v$ possesses the largest priority in $X_v$.

Now condition on $X$ and the event $U_v = x$.
The probability of $A_v$ equals $x^{r-1}$.
Applying Jensen's inequality to the remaining priorities in~\eqref{eq:entropy_chain} produces
\begin{equation}\label{eq:jensen_entropy}
H(X) \le \E_X \sum_v \int_0^1 x^{r-1} \log \E_U\bigl[\mathcal{N}_v \bigm| X, U_v = x, A_v\bigr] \, dx.
\end{equation}
This step conditions solely on the support size estimate, without replacing the conditional entropy by one conditioned on the entire matching.

For a fixed matching $X$, call a labeled hyperedge exceptional if it contains two vertices in a single edge of $X$.
Let $B_v$ count the exceptional labeled edges incident to $v$.
Since $X$ contains exactly $N/r$ edges, the total number of exceptional labeled hyperedges is at most $(N/r)\binom{r}{2}\Delta_2$.
Consequently,
\begin{equation}\label{eq:exceptional_sum}
\sum_v B_v \le N \binom{r}{2}\Delta_2.
\end{equation}

A non exceptional edge through $v$ intersects $r - 1$ distinct other edges of $X$, each in exactly one vertex.
Such an edge remains available only if every vertex in those $r - 1$ matching edges has priority strictly below $x$.
Otherwise, at least one of those vertices would have revealed its matching edge earlier, excluding the candidate.
Because they lie strictly outside $X_v$, the $r(r - 1)$ priorities involved are mutually independent, even after conditioning on the event $A_v$.
Therefore,
\[
\E_U\bigl[\mathcal{N}_v \bigm| X, U_v = x, A_v\bigr] \le 1 + B_v + K x^{r(r-1)}.
\]
The additional unit provides a convenient positive lower bound throughout.
Applying the concavity of the logarithm across all vertices $v$, together with the sum bound~\eqref{eq:exceptional_sum}, we obtain
\[
H(X) \le N \int_0^1 x^{r-1} \log\bigl(K x^{r(r-1)} + K\delta\bigr) \, dx.
\]
Factoring out $K$ reduces this integral to
\[
H(X) \le \frac{N}{r}\bigl(\log K - (r - 1)\bigr) + N I_r(\delta),
\]
where the remainder integral is given by
$
I_r(\delta) = \int_0^1 x^{r-1} \log\bigl(1 + \delta x^{-r(r-1)}\bigr) \, dx.
$

Applying the change of variables $x = \delta^{1/(r(r-1))} y$ transforms this remainder into
\begin{equation}\label{eq:integral_sub}
I_r(\delta) = \delta^{1/(r-1)} \int_0^{\delta^{-1/(r(r-1))}} y^{r-1} \log\bigl(1 + y^{-r(r-1)}\bigr) \, dy.
\end{equation}
The integrand behaves as $O_r(y^{r-1}(1 + |\log y|))$ near the origin and is bounded by $y^{-(r-1)^2}$ for all $y \ge 1$.
Because $r \ge 3$, the integral over the entire half line $(0, \infty)$ converges to a finite constant depending only on $r$.
Hence $I_r(\delta) = O_r(\delta^{1/(r-1)})$.
Since $H(X) = \log M(\mathcal{H})$, the estimate~\eqref{eq:luriabound} follows, which completes the proof.
\end{proof}
\section{Further counting consequences}\label{app:consequences}

We prove Corollary~\ref{cor:alphabet} and the fixed-coverage estimate stated in the introduction. We use~\cite[Theorem~2]{AsratianKuzjurin} in the following form. Fix an integer $h\ge2$ and $0<\varepsilon<1/2$. If an $h$-uniform hypergraph on $N$ vertices has all degrees $(1+o(1))D$, where $D\to\infty$, and maximum codegree $o(D)$, then, for sufficiently large $D$, it has at least $\exp((1-2\varepsilon)(N/h)\log D)$ matchings, each of size at least $(1-\varepsilon)N/h$. In particular, its total number of matchings is at least $\exp((1-o(1))(N/h)\log D)$. All applications below are to exactly regular hypergraphs.

\begin{proof}[Proof of Corollary~\ref{cor:alphabet}]
Write $N=q^d$ and $B=e d^\beta$. For $A\subseteq[q]^d$, let $g(A)$ count partitions of $A$ with dimensions in $\mathcal D$. We first show by induction on $|A|$ that $g(A)\le B^{|A|}$. The empty set has one partition. For nonempty $A$, fix a vertex $v$ and classify each partition by the part containing $v$. At most $\binom dr$ coordinate $r$-faces contain $v$. Hence the induction step follows from
\[
\sum_{\substack{r\in\mathcal D\\r\le d}}\binom dr B^{-q^r}
\le\sum_{r\ge0}\frac{e^{-q^r}}{r!}
\le e^{-1}\sum_{r\ge0}\frac1{r!}=1,
\]
where $r-\beta q^r\le0$. Thus $\log f^{(q)}_{\mathcal D}(d)\le\beta N\log d+N$.

Choose a fixed $r_*\in\mathcal D$ attaining $\beta$. Such an integer exists because $\beta>0$ and $r/q^r\to0$. On $[q]^k$, let $\mathcal H_k$ be the hypergraph whose edges are all coordinate $r_*$-faces. It is $Q=q^{r_*}$-uniform, has degree $D_k=\binom{k}{r_*}$, and has maximum codegree $\binom{k-1}{r_*-1}$. Its relative maximum codegree is $r_*/k\to0$. By~\cite[Theorem~2]{AsratianKuzjurin}, there is a family $\mathcal A_k$ of matchings with $\log|\mathcal A_k|\ge(\beta-o(1))q^k\log k$.

Group these matchings by their uncovered vertex sets. There are at most $K=2^{q^k}$ groups. In the $Q$ parallel copies of $[q]^k$ in $[q]^k\times[q]^{r_*}$, choose matchings with a common uncovered set $U$. Cover the remaining vertices by the faces $\{u\}\times[q]^{r_*}$, $u\in U$. The resulting partition is purely $r_*$-dimensional. The construction is injective: new parts have all their free coordinates among the new coordinates, whereas old parts have them among the original coordinates. The power-mean inequality therefore yields
$f^{(q)}_{\{r_*\}}(k+r_*)\ge|\mathcal A_k|^Q/K^{Q-1}$.
The logarithmic loss is $O_{q,r_*}(q^{k+r_*})$, proving the lower bound after writing $d=k+r_*$.

It remains to prove the assertion about typical dimensions. If $\mathcal D\setminus I$ is empty, this is immediate. Otherwise define
$g=\beta-\sup_{r\in\mathcal D\setminus I}r/q^r>0$ and $\theta=g/2$.
The gap is positive because $r/q^r\to0$ and $\beta>0$. For a partition $P$ of any $A$, let $W(P)$ be its number of vertices in parts of dimension outside $I$. The same induction gives
$\sum_Pd^{\theta W(P)}\le B^{|A|}$:
the normalized induction sum is at most
$\sum_{r\in\mathcal D,r\le d}\binom dr
d^{\theta q^r\mathbf1_{\{r\notin I\}}}B^{-q^r}\le1$,
using $r-(\beta-\theta)q^r\le0$ for dimensions outside $I$.
Consequently, for each fixed $\varepsilon>0$,
$\Prob(W(P)\ge\varepsilon N)
\le\exp(-\theta\varepsilon N\log d+o(N\log d))$,
where we divide by the first-order lower bound already proved.
This completes the proof.
\end{proof}

\begin{proof}[Proof of the fixed-coverage estimate]
Fix $q\ge2$ and $0<\theta<1$. Write $N=q^d$, $m=\lfloor\theta N/q\rfloor$, and $L=Nd/q$, the total number of coordinate lines. The upper bound
$K_{q,\theta}(d)\le\binom Lm$ implies
$\log K_{q,\theta}(d)\le(\theta/q)N\log d+O_{q,\theta}(N)$.

For the lower bound, fix $0<\delta<(1-\theta)/2$. The line hypergraph is $q$-uniform and $d$-regular, and its maximum codegree is one. By~\cite[Theorem~2]{AsratianKuzjurin}, it has a family $\mathcal M$ of at least $\exp((1-2\delta)(N/q)\log d)$ matchings, each containing at least $(1-\delta)N/q$ lines. From each member of $\mathcal M$, retain exactly $m$ lines according to a fixed ordering. Given the retained matching, each original matching is determined by at most $\lfloor N/q\rfloor-m$ additional lines. Hence each image has at most
$\sum_{j=0}^{\lfloor N/q\rfloor-m}\binom Lj$
preimages. The logarithm of this sum is at most
$((1-\theta)/q)N\log d+O_{q,\theta}(N)$.
Thus
$\log K_{q,\theta}(d)\ge((\theta-2\delta)/q)N\log d-O_{q,\theta}(N)$.
Letting $d\to\infty$ and then $\delta\to0$ proves the claim.
\end{proof}

\end{document}